\documentclass [12pt]{article}
\usepackage{amssymb}
\usepackage{amsfonts}
\usepackage{graphicx}
\usepackage{amsmath}
\usepackage{mathrsfs}
\usepackage{xcolor}
\usepackage{lipsum}
\usepackage[pdftex,hmargin={3cm,3cm},vmargin={2cm,2cm}]{geometry}
\usepackage[pdftex,bookmarks=false,colorlinks=true,citecolor=blue]{hyperref}
\newtheorem{theorem}{Theorem}[section]

\newtheorem{assumption}[theorem]{Assumption}

\newtheorem{definition}[theorem]{Definition}

\newtheorem{lemma}[theorem]{Lemma}

\newtheorem{proposition}[theorem]{Proposition}
\newtheorem{remark}[theorem]{Remark}

\usepackage[pdftex,bookmarks=false,colorlinks=true,citecolor=blue]{hyperref}
\everymath{\displaystyle}
\newenvironment{proof}[1][Proof]{\textbf{#1.} }{\ \hfill\rule{0.5em}{0.5em}}

\usepackage[numbers]{natbib}
\numberwithin{equation}{section}
\renewcommand{\d}{{\rm d}}

\newcommand{\R}{\mathbb{R}}
\title{Stochastic Evolution Equations in an Invariant Subspace: An Integrated Semigroup Approach}

\author{
 Moustapha Dieye$^{a}$, Arnaud Ducrot$^{b,*}$, Fatima Zahra Lahbiri$^{c}$,\\
 and Ousmane Seydi$^{b}$
}

\date{
    {\small $^{a}$École Polytechnique de Thiès, Sénégal} \\
    {\small $^{b}$Université Le Havre Normandie, LMAH UR 3821, 76600 Le Havre, France} \\
    {\small $^{c}$Fakultät für Mathematik und Informatik, FernUniversität Hagen, Germany} \\
    {\small $^*$Corresponding author: arnaud.ducrot@univ-lehavre.fr}
}

\begin{document}
\maketitle
\begin{abstract}
We study a class of semilinear stochastic evolution equations governed by
non-densely defined operators and motivated by transport--diffusion models with
boundary noise. %Since the classical $C_0$-semigroup framework is not directly
%applicable, the equations are formulated by means of integrated semigroups.
We develop a stochastic integrated semigroup approach in a general UMD Banach
space framework and prove existence, uniqueness and regularity results for mild
solutions under assumptions adapted to non-densely defined operators.

\vspace{0.2in}\noindent \textbf{Key words} Stochastic transport-diffusion equations; Integrated semigroup; UMD Banach spaces; Stochastic convolutions; $\gamma$-radonifying operators.

%\vspace{0.1in}\noindent \textbf{MSC 2020:}  {\bf 47D06, 37H05, 47D62, 60H40}.
\end{abstract}
\section{Introduction}

Many stochastic evolution equations arising in structured population dynamics, boundary noise problems, and transport-diffusion models lead naturally to
linear operators whose domains are not dense in the underlying state space. 

The type of problem we have in mind is illustrated by the following nonlinear
transport--diffusion equation with stochastic boundary forcing
\begin{equation}\label{Pb1-intro}
\begin{cases}
(\partial_t+\partial_a-\Delta_x) v(t,a,x)
=f(t,a,x,v(t,a,x)),
&t>0,\ a>0,\ x \in D,\\[0.3em]
\nabla v(t,a,x)\cdot \nu(x)
=h(t,a,x,v(t,a,x)) Q\dot W_H(t),
&t>0,\ a>0,\ x \in \partial D,\\[0.3em]
v(t,0,x)
=g(t,x,v(t,\cdot,\cdot)),
&t>0,\ x\in D,\\[0.3em]
v(0,a,x)
=v_0(a,x),
&a\geq 0,\ x\in D.
\end{cases}
\end{equation}
Here \(D\subset\mathbb R^n\) is a bounded domain with smooth boundary
\(\partial D\), \(W_H\) is an \(H\)-cylindrical Brownian motion, and \(Q\)
describes the spatial regularity of the boundary noise through the trace space.

This example combines several features that are difficult to handle
simultaneously: a non-densely defined linear operator, nonlinear source and
boundary terms, a transport term in the structuring variable \(a\), a
non-homogeneous boundary condition at \(a=0\), and a stochastic perturbation
acting through the Neumann boundary condition.

It is worth emphasizing that the analytical difficulty is already present
before the stochastic perturbation is introduced. Even the corresponding
deterministic transport--diffusion problem with non-homogeneous boundary
conditions does not fit directly into the standard \(C_0\)-semigroup
framework. For age-structured equations combining transport, spatial
diffusion and non-homogeneous boundary conditions, Ducrot, Magal and Thorel
\cite{Ducrot2021} developed an integrated semigroup approach establishing the
appropriate well-posedness theory. The stochastic problem considered here
builds on this deterministic structure and introduces the additional
difficulty of giving a rigorous meaning to the stochastic boundary forcing
while preserving the natural non-densely defined formulation.

The presence of non-homogeneous boundary conditions and additional structuring
variables naturally leads to abstract evolution equations whose linear part is
no longer densely defined in the underlying state space. As a consequence, the
classical Hille--Yosida theory for \(C_0\)-semigroups breaks down. Several
approaches have been developed to deal with such problems. In the deterministic
setting, a successful approach is provided by the theory of integrated
semigroups.

Integrated semigroup theory was initiated by Arendt
\cite{Arendt1987,Arendt1987a} and subsequently developed in several directions;
see, among others, \cite{ArendtEtAl2011,Thieme1990,MagalRuan2007,MagalRuan2018,
DucrotEtAl2010,DucrotMagal2020}. It provides a natural framework for
non-densely defined evolution equations and has been used extensively for
population models, neutral delay equations, and parabolic problems with
nonlinear or non-homogeneous boundary conditions.

In the stochastic setting, the classical theory of evolution equations was
first developed predominantly in Hilbert spaces and within the
\(C_0\)-semigroup framework; see, for instance,
\cite{DaPratoZabczyk1996,DaPratoZabczyk2014} and the references therein.
Passing from Hilbert to Banach spaces requires a more delicate stochastic
integration theory. Earlier approaches were developed in spaces with
martingale type \(2\) and related geometric properties; see, for example,
\cite{Brzezniak1997}. A systematic operator-theoretic theory of stochastic
integration in UMD Banach spaces was developed by van Neerven, Veraar and Weis
\cite{Van2007,vanNeervenEtAl2008}, with
\(\gamma\)-radonifying operators playing the role of Hilbert--Schmidt
operators. In particular, the natural integrability condition is formulated in
terms of
\[
\gamma\big(L^2(0,T;H),E\big),
\]
while for Banach spaces of type \(2\) the embedding
\[
L^2\big(0,T;\gamma(H,E)\big)
\hookrightarrow
\gamma\big(L^2(0,T;H),E\big)
\]
leads to the simpler stochastic estimates used in the present paper.

Stochastic equations associated with integrated or, more generally,
regularized semigroups had already been considered in separable Hilbert spaces.
Filinkov and Maizurna \cite{Filinkov2001} studied integrated solutions of
stochastic evolution equations with additive noise. Melnikova, Filinkov and
Anufrieva \cite{MelnikovaFilinkovAnufrieva2002} subsequently developed a
broader treatment of linear stochastic evolution equations, including the case
of generators of integrated semigroups and distributional solution concepts.
Melnikova and Filinkov \cite{MelnikovaFilinkov2009} later considered stochastic
Cauchy problems generated by regularized semigroups and also treated
semilinear equations with Lipschitz drift and diffusion coefficients driven by
a \(Q\)-Wiener process. Related generalized formulations in spaces of abstract
stochastic distributions and ultra-distributions were developed in
\cite{MelnikovaFilinkov2009Generalized}. These works constitute an important
precursor to the stochastic use of integrated and regularized semigroup
methods, but their functional setting and solution theory are essentially
Hilbert-space based.

A different line of research concerns stochastic forcing acting through the
boundary. Early works on parabolic equations with white-noise boundary
conditions can be found in \cite{DaPrato1993,DaPratoZabczyk1996}.
Stochastic boundary control problems for heat-type equations were subsequently
investigated in
\cite{Debussche-Fuhrman-Tessitore,Fabbri-Goldys,Gozzi-Rouy-Swiech,
Guatteri-Masiero,Masiero2010}, while Dirichlet white-noise boundary conditions
were studied, among others, in \cite{Brze-GolPR,Goldys-Peszat}. Of particular
relevance here is the work of Schnaubelt and Veraar
\cite{SchnaubeltVeraar2011}, who established well-posedness and pathwise
regularity for semilinear non-autonomous parabolic equations with both boundary
and interior noise in an \(L^p\)-setting. Their analysis uses the UMD/type \(2\)
stochastic integration framework and reformulates the boundary noise as a
perturbation taking values in extrapolation spaces associated with the
densely-defined parabolic realization of the differential operator. This gives
a powerful treatment of stochastic boundary conditions within the classical
parabolic evolution framework.

More recently, stochastic evolution equations with a non-densely defined
linear part have been investigated directly by integrated semigroup methods.
Neam{\c t}u \cite{Neamtu2020} considered ill-posed Stratonovich stochastic
evolution equations in a separable Banach space, motivated in particular by
problems with nonlinear boundary conditions, and established random stable and
unstable manifolds. In that approach, the multiplicative Stratonovich noise is
removed by a random transformation, leading to a random non-autonomous
evolution equation to which deterministic integrated semigroup techniques can
be applied. Li and Zeng \cite{LiZeng2022} subsequently developed center
manifold results for ill-posed stochastic evolution equations with non-dense
domain. More recently, Wang and Li \cite{wang2025stationary} studied stationary
distributions for stochastic evolution equations with non-dense domain, with
applications to stochastic age-structured and parabolic models.

The present work lies at the intersection of these different developments.
Its novelty is not the use of integrated semigroups in stochastic evolution
equations per se. Rather, we combine the direct It\^o integration theory in UMD
Banach spaces with an integrated semigroup framework for non-densely defined
operators, in a setting designed to accommodate stochastic boundary forcing.
In contrast with the extrapolation-space approach to parabolic boundary noise,
we work directly with the non-densely defined operator and its integrated
semigroup. In contrast with random-transformation approaches to ill-posed
Stratonovich equations, the stochastic integral is kept explicitly in the
variation-of-constants formula and is driven by an \(H\)-cylindrical Brownian
motion.

A further feature of our framework is the use of an intermediate Banach space
\(Y\), continuously and densely embedded in \(\overline{D(A)}\), which is the
natural phase space for the nonlinear problem. The stochastic coefficient takes
values in \(\gamma(H,X_1)\) for a suitable subspace \(X_1\subset X\), and the
regularizing properties of the time derivative
\[
S_A'(\cdot)_{\mid X_1}:X_1\longrightarrow Y
\]
are used to recover continuous \(Y\)-valued trajectories. This makes it
possible to treat the transport structure and the stochastic boundary forcing
in a common functional setting without replacing the original non-densely
defined problem by a stochastic equation on an extrapolation space.

Following this viewpoint, equations of the form \eqref{Pb1-intro} lead to
abstract stochastic evolution equations with a non-densely defined linear part.
This motivates the study of

\begin{equation}\label{System}
\begin{cases}
du(t)=\big[A u(t)+F(t,u(t))\big]\,dt
      +G(t,u(t))\,\d W_H(t),\qquad t>0,\\[0.4em]
u(0)=u_0\in Y.
\end{cases}
\end{equation}
Here \(X\) is a separable UMD Banach space of type \(2\); typical examples include
\(L^p\)-spaces, Sobolev spaces \(W^{s,p}\), and Besov spaces \(B^s_{p,q}\),
with suitable indices, for instance \(p,q\in[2,\infty)\). The operator
\(A:D(A)\subset X\to X\) is a linear operator with non-dense domain, satisfying
a weak Hille--Yosida condition in the framework of integrated semigroups; see
Assumption~\ref{ASS1}. The space \(Y\) is a Banach space such
that
\[
Y\hookrightarrow \overline{D(A)},
\qquad
Y \text{ is dense in } \overline{D(A)}.
\]
The deterministic nonlinearity \(F\) is defined on \(\mathbb{R}_+\times Y\) and
takes values in \(X\). The stochastic coefficient \(G\) is defined on
\(\mathbb{R}_+\times Y\) with values in a suitable space of
\(\gamma\)-radonifying operators (see Section \ref{Section:Radonifying}),
denoted by \(\gamma(H,X_1)\), where \(X_1\subseteq X\), \(H\) is a Hilbert
space, and \(W_H\) is an \(H\)-cylindrical Brownian motion adapted to a
filtration \(\{\mathcal{F}_t\}_{t\geq 0}\).

The main analytical contribution is the construction of a stochastic integrated
semigroup formulation of \eqref{System} directly in \(Y\). The stochastic term
in the corresponding variation-of-constants formula is expressed through
\[
\frac{\d}{\d t}
\int_0^t S_A(t-s)G(s,u(s))\,\d W_H(s).
\]
The central issue is therefore not only to define the integrated stochastic
convolution, but also to prove that it is differentiable in time in an
appropriate sense and that its derivative admits continuous \(Y\)-valued
trajectories. Under suitable regularity assumptions on
\(S_A'(\cdot)_{\mid X_1}\), we establish the required stochastic convolution
estimates, justify this differentiation, and obtain existence, uniqueness and
regularity of mild solutions in \(Y\).

The paper is organized as follows. In Section \ref{sec:abstract-setting}, we recall some preliminary 
results on integrated semigroups together with deterministic estimates that
will be used throughout the paper. Section \ref{Section:Radonifying} is devoted to 
$\gamma$-radonifying operators and stochastic integration in UMD Banach
spaces. Section \ref{sec:solution-concepts} contains the main analytical results on stochastic
convolutions associated with integrated semigroups. In particular, we establish
continuity and regularity properties for the integrated stochastic convolution
and justify the differentiation under the stochastic integral sign. In Section \ref{equivalence-SC} we prove the main well-posedness results together with the equivalence between solution concepts. Finally, Section \ref{sec:06} is devoted to the 
transport--diffusion problem \eqref{Pb1-intro}.

\section{Preliminaries for the deterministic part}\label{sec:abstract-setting}
We briefly summarize several facts concerning integrated semigroups that will be needed throughout the paper. More precisely, we give the functional setting developed in \cite{ducrot:hal-05640553} in order to deal with the deterministic part of \eqref{System} on $Y$. In case of $Y=\overline{D(A)}$, we refer to the monograph of Magal and Ruan \cite{MagalRuan2018} and the references cited therein for a detailed presentation. Let $(X,\|\cdot\|_X)$ be a Banach space. We consider a linear operator 
\[
A : D(A)\subseteq X \to X,
\]
which is not necessarily densely defined. We introduce the closed subspace
\[
X_0 := \overline{D(A)},
\]
the closure of $D(A)$ in $X$ and the operator
\begin{equation*}
A_0:=A_{|X_0},
\end{equation*}
the restriction of $A$ on $X_0$. We impose the following structural condition on $A$.
\begin{assumption}\label{ASS1}
The operator $A$ satisfies the weak Hille--Yosida property, namely:
\begin{itemize}
\item[(i)] There exist constants $\omega_A\in\mathbb{R}$ and $M_A\geq 1$ such that 
$(\omega_A,+\infty)\subset \rho(A)$ and
\[
\|(\lambda-A)^{-k}\|_{\mathcal L(X_0)}
\leq \frac{M_A}{(\lambda-\omega_A)^k},
\qquad 
\forall \lambda>\omega_A,\; k\geq 1.
\]
\item[(ii)] For every $x\in X$, one has 
\[
(\lambda-A)^{-1}x \rightarrow 0 
\quad \text{as } \lambda\to +\infty.
\]
\end{itemize}
\end{assumption}
In addition to Assumption \ref{ASS1}, we also required the following assumption. 
\begin{assumption}\label{ASS3} 
Assume that \(Y\) is a Banach space continuously embedded into \(X_0\),
\[
Y\hookrightarrow X_0,
\]
with the following properties:
\begin{itemize}
\item[\rm{(i)}] $(\lambda-A)^{-1}(X)\subset Y$ and
\[
(\lambda-A)^{-1}:(X,\|\cdot\|_X)\to(Y,\|\cdot\|_Y)
\]
is bounded for all $\lambda>\omega_A$;

\item[\rm{(ii)}] $T_{A_0}(t)Y\subset Y$,
$T_{A_0}(t)|_Y\in\mathcal L(Y)$ for all $t\geq0$, and the map
\[
(t,y)\mapsto T_{A_0}(t)y
\]
is continuous from $[0,\infty)\times Y$ into $Y$.
\end{itemize}
\end{assumption}
\begin{remark}
Note that $(i)$ ensures that $D(A)\subset Y$, so that $Y$ is densely embedded in $X_0$. In other words one has $\overline{Y}=X_0$.
\end{remark}
Define the linear operator $A_Y:D(A_Y)\subset Y\to Y$, the part of $A$ in $Y$, by
\begin{equation*}
D(A_Y)=\{x\in D(A)\cap Y,\;Ax\in Y\}\text{ and }A_Yx=Ax,\;\forall x\in D(A_Y).
\end{equation*}
Then under Assumptions \ref{ASS1} and \ref{ASS3}, it follows from Magal and Ruan \cite[Lemma 3.1]{MagalRuan2009a} that the operator $A_Y:D(A_Y)\subset Y\to Y$ satisfies $\rho(A)=\rho(A_Y)$ and 
\begin{equation*}
D(A_Y)=\left(\lambda-A\right)^{-1}Y,\;\lambda\in \rho\left(A_Y\right)\text{ and } \left(\lambda-A_Y\right)^{-1}={\left(\lambda-A\right)^{-1}}{|_Y}.
\end{equation*}
Moreover, we have from \cite{ducrot:hal-05640553} that the linear operator $A_{0Y}$ is the infinitesimal generator of the strongly continuous $\left\{T_{A_{0Y}}(t)\right\}_{t\geq 0}$ and
there exist $M_Y\geq 1$ and $\omega_Y\in\R$ such that
\begin{equation}\label{1/2-group}
\left\|T_{A_{0Y}}(t)\right\|_{\mathcal L(Y)}\leq M_Y e^{\omega_Y t},\;\forall t\geq 0.
\end{equation}
Moreover, $A$ generates a unique integrated semigroup $\left\{S_A(t)\right\}_{t\geq 0}\subset \mathcal L(X;Y)$ that is defined for each $x\in X$, $t\geq 0$ and $\mu>\omega_A$ by
\begin{equation}\label{e1}
S_A(t)x=\mu \int_0^t T_{A_{0Y}}(s)(\mu-A)^{-1}x\d s+(\mu-A)^{-1}x-T_{A_{0Y}}(t)(\mu-A)^{-1}x.
\end{equation}
It furthermore satisfies
\begin{itemize}
\item[(i)] For each $x\in X$ and $t\geq 0$,
\begin{equation*}
\int_0^t S_A(s)\d s\in D(A)\text{ and }S_A(t)x=A\int_0^t S_A(s)\d s+tx;
\end{equation*}
\item[(ii)] For all $t,h\geq 0$
\begin{equation}\label{constant-var}
S_A(t+h)-S_A(h)=T_{A_{0Y}}(h)S_A(t).
\end{equation}
\item[(iii)] $(t,x)\mapsto S_A(t)x$ is continuous from $[0,\infty)\times X$ into $(Y,\|.\|_Y)$.
\end{itemize}
\medskip
We continue this section by recalling some results about the variation of constants formula. To do this, we define for each $\tau>0$ and $f \in L^1(0,\tau;X)$ the convolution $S_A *f$ by 
$$
(S_A *f)(t):=\int_0^t S_A(t-s)f(s) \d s,\ \forall t\in [0,\tau],
$$
and if $t \mapsto (S_A *f)(t)$ is differentiable, we set 
\begin{equation}
(S_A \diamond f)(t):=\dfrac{\d}{\d t}\int_0^t S_A(t-s)f(s) \d s,\ \forall t\in [0,\tau].
\end{equation}
The existence of solution of the non homogeneous Cauchy problem 
\begin{equation}\label{Pb3.5}
\dfrac{\d u(t)}{\d t}=A u(t)+f(t),\ t>0,\ u(0)=y\in Y    
\end{equation}
relies on the following assumption. 
\begin{assumption}\label{ASS4} We assume that there exists $\tau_Y^\star>0$ and a non-decreasing function $\delta^\star_Y:\left[0,\tau^\star_Y\right]\to [0,\infty)$ with 
$$
\lim_{t\to 0^+}\delta^\star_Y(t)\to 0,
$$ 
such that for each $f\in C^1\left(\left[0,\tau^\star_Y\right];X\right)$ one has
\begin{equation*}
\left\|\left(S_A\diamond f\right)(t)\right\|_Y\leq \delta^\star_Y(t)\sup_{s\in [0,t]}\|f(s)\|_X,\;\forall t\in \left[0,\tau^\star_Y\right]. 
\end{equation*}
\end{assumption}
The following Lemma is proved in \cite{ducrot:hal-05640553}.
\begin{lemma}\label{LE2.3}
Let Assumptions \ref{ASS1}, \ref{ASS3} and \ref{ASS4} be satisfied. For each continuous function $f\in C([0,\infty);X)$, the function $(S_A\ast f)\in C^1([0,\infty);Y)\cap C\left([0,\infty);D(A)\right)$ and the function $u(t)=\frac{\d }{\d t}(S_A\ast f)(t)$ is the unique mild solution of the abstract Cauchy problem
\begin{equation*}
\frac{\d u(t)}{\d t}=Au(t)+f(t),\;t>0\text{ with }u(0)=0,
\end{equation*}
namely it satisfies
\begin{equation*}
u(t)=A\int_0^t u(s)\d s+\int_0^t f(s)\d s,\;\forall t\geq 0.
\end{equation*}
Moreover there exists a non-decreasing function $\delta_Y:[0,\infty)\to [0,\infty)$ with $\delta(t)\to 0$ as $t\to 0^+$ such that for all $f\in C\left([0,\infty);X\right)$, one has
\begin{equation*}
\left\|\frac{\d }{\d t}(S_A\ast f)(t)\right\|_Y\leq \delta_Y(t)\sup_{s\in [0,t]}\|f(s)\|_X,\text{ for all $t\geq 0$}.
\end{equation*} 
\end{lemma}
We also have the following results \cite{ducrot:hal-05640553}. 
\begin{proposition}
Let Assumptions \ref{ASS1}, \ref{ASS3} and \ref{ASS4} be satisfied. 
For each $\tau>0$, each $y\in Y$ and $f\in C([0,\tau];X)$, Problem \ref{Pb3.5} has a unique mild solution $u\in C([0,\tau];Y)$, that is given by
\begin{equation*}
u(t)=T_{A_{0Y}}(t)y+\left(S_A\diamond f\right)(t),\;t\in [0,\tau].
\end{equation*}
Furthermore, we have 
\begin{equation}\label{approx}
\left(S_A\diamond f\right)(t)=\lim_{\lambda\to \infty}\int_0^t T_{A_{0Y}}(t-s)\lambda(\lambda-A)^{-1}f(s)\d s \text{ in } (Y,\Vert \cdot \Vert_Y),
\end{equation}
and the following estimate holds true
\begin{equation*}
\|u(t)\|\leq M_Y e^{\omega_Y t} \|y\|_Y+\delta_Y(t)\sup_{s\in [0,t]}\|f(s)\|_X,\;\forall t\in [0,\tau],
\end{equation*}
wherein the constants $M_Y$ and $\omega_Y$ are defined in \eqref{1/2-group} while the function $\delta_Y$ is provided by Lemma \ref{LE2.3} above.
\end{proposition}
\section{On \texorpdfstring{$\gamma$}{gamma}-radonifying operators and stochastic integration}
\label{Section:Radonifying}
We collect here the basic material on \(\gamma\)-radonifying operators and
Banach-valued stochastic integration which will be used throughout the paper.
In this section only, \(U\) denotes a real separable Hilbert space and
\(E\) denotes a Banach space. We refer to the monograph \cite{Hytonen2018} for a detailed exposition of this subject.

\paragraph{On \texorpdfstring{$\gamma$}{gamma}-radonifying operators.}
Let \((\gamma_n)_{n\geq1}\) be a sequence of independent standard Gaussian
random variables on an auxiliary probability space, and let
\((e_n)_{n\geq1}\) be an orthonormal basis of \(U\). A bounded linear
operator \(R:U\to E\) is called \(\gamma\)-radonifying if the Gaussian
series
\[
\sum_{n\geq1}\gamma_n R e_n
\]
converges in \(L^2(\Omega;E)\). In this case, one sets
\[
\|R\|_{\gamma(U,E)}
:=
\left(
\mathbb E
\left\|
\sum_{n\geq1}\gamma_n R e_n
\right\|_E^2
\right)^{1/2}.
\]
This definition, as well as the norm above, is independent of the chosen
orthonormal basis of \(U\). We denote by
\(\gamma(U,E)\) the space of all \(\gamma\)-radonifying operators
from \(U\) into \(E\).

When \(E\) is a Hilbert space, this space coincides with the Hilbert--Schmidt
class \cite[Proposition 9.2.9.]{Hytonen2018}:
\[
\gamma(U,E)=\mathcal L_2(U,E),
\qquad
\|R\|_{\gamma(U,E)}
=
\|R\|_{\mathcal L_2(U,E)}.
\]
Thus \(\gamma(U,E)\) is the natural substitute for Hilbert--Schmidt
operators in Banach spaces. In the proof of our main results, we shall use the fact that \(\gamma\)-radonifying operators form an operator
ideal. More precisely, if \(U_1\) is another Hilbert space, \(E_1\) another
Banach space, \(R\in\gamma(U,E)\), \(K\in\mathcal L(U_1,U)\), and
\(L\in\mathcal L(E,E_1)\), then
\[
LRK\in\gamma(U_1,E_1),
\]
and
\[
\|LRK\|_{\gamma(U_1,E_1)}
\leq
\|L\|_{\mathcal L(E,E_1)}
\|R\|_{\gamma(U,E)}
\|K\|_{\mathcal L(U_1,U)}.
\]
Let \((\Omega,\mathcal A,\mathbb P)\) be a probability space endowed with a
filtration \(\mathbb F=(\mathcal F_t)_{t\geq0}\).
\paragraph{Cylindrical Brownian motion.}
A cylindrical Brownian motion
on \(U\), adapted to \(\mathbb F\), is a family of bounded linear operators $W_U=(W_U(t))_{t\geq 0}$ from $U$ to $L^2(\Omega)$ such that 
\begin{itemize}
    \item $W_Uh=(W_U(t)h)_{t\geq 0}$ is is real-valued Brownian motion for each $h\in U$
    \item $\mathbb E(W_U(s)g\cdot W_U(t)h)=(s\wedge t)[g,h]_{U}$ for all $t,s\geq 0$, $g,h \in U$. 
\end{itemize}
\[
W_U:L^2(\mathbb R_+;U)\rightarrow L^2(\Omega)
\]
such that, for all \(f,g\in L^2(\mathbb R_+;U)\), \(W_U(f)\) is centered
Gaussian,
\[
\mathbb E\big[W_U(f)W_U(g)\big]
=
\int_0^\infty (f(t),g(t))_U\,dt,
\]
and \(W_U(f)\) is \(\mathcal F_t\)-measurable whenever \(f\) is supported in
\([0,t]\), while it is independent of \(\mathcal F_t\) whenever \(f\) is
supported in \([t,\infty)\).
\paragraph{Stochastic integration.}
A process $\Phi:[0,\tau]\times\Omega\to E$ is called strongly progressively measurable if, for every \(t\in[0,\tau]\), the
restriction $\Phi|_{[0,t]\times\Omega}$ is strongly measurable with respect to $\mathcal B([0,t])\otimes\mathcal F_t$.  We denote by
\[
L^p_{\mathcal P}\big(\Omega;L^2(0,\tau;E)\big),\ p\geq 1,
\]
the subspace of \(L^p(\Omega;L^2(0,\tau;E))\) consisting of strongly progressively
measurable processes. In particular, every progressively measurable process is adapted. Let \(\tau>0\). For an elementary adapted process of the form
\[
\Phi(s,\omega)
=
\mathbf 1_{(a,b]}(s)\mathbf 1_B(\omega)\, h\otimes x,
\qquad
0\leq a<b< \tau,\quad B\in\mathcal F_a,
\]
where \(h\in U\), \(x\in E\), and
\[
(h\otimes x)(k)=(k,h)_{U}x,
\qquad k\in U,
\]
the stochastic integral is defined by
\[
\int_0^\tau \Phi(s)\,\d W_{U}(s)
=
\mathbf 1_B
\big(
W_{U}(b)h-W_{U}(a)h
\big)x.
\]
The stochastic integral is first defined on elementary adapted processes by
the above formula and is then extended by linearity and completion. The
following fundamental estimate is available in the Banach-valued stochastic
integration literature; see, for instance,
\cite{Brzezniak1997,Van2007,Veraar2010,Hytonen2018}.
\begin{proposition}\label{prop:stochastic-integral-UMD-type2-0}
Let \(E\) be a UMD Banach space of type \(2\), and let \(p\in[1,\infty)\). Then the mapping
\[
\Phi\mapsto
\left(t\mapsto \int_0^t \Phi(s)\,\d W_{U}(s)\right)
\]
extends uniquely to a continuous linear operator
\[
L^p_{\mathcal P}\big(\Omega;L^2(0,\tau;\gamma(U,E))\big)
\rightarrow
L^p\big(\Omega;C([0,\tau];E)\big).
\]
Moreover, there exists a constant \(C_{p,E}>0\) such that, for every
\[
\Phi\in
L^p_{\mathcal P}\big(\Omega;L^2(0,\tau;\gamma(U,E))\big),
\]
one has
\[
\mathbb E\sup_{0\leq t\leq \tau}
\left\|
\int_0^t \Phi(s)\,\d W_{U}(s)
\right\|_E^p
\leq
C_{p,E}^p\,
\mathbb E
\|\Phi\|_{L^2(0,\tau;\gamma(U,E))}^p .
\]
\end{proposition}

Consequently, if
\[
\Phi\in
L^p_{\mathcal P}\big(\Omega;L^2(0,\tau;\gamma(U,E))\big),
\]
then
\[
t\mapsto \int_0^t \Phi(s)\,\d W_{U}(s)
\]
is well defined as an \(E\)-valued continuous process belonging to
\(L^p(\Omega;C([0,\tau];E))\). Next, we recall the following stochastic Fubini theorem \cite{vanNeervenEtAl2008,Hytonen2018}
\begin{lemma}[Stochastic Fubini theorem]\label{lem:stochastic-fubini}
Let \(\tau>0\), and let \(\Phi:(0,\tau)\times(0,\tau)\times\Omega \to U\) be a strongly measurable function such that
\[
\int_0^\tau
\left(
\int_0^\tau
\|\Phi(s,t)\|_U^2\,dt
\right)^{1/2}
\d s
<\infty
\quad \text{almost surely}.
\]
Then the following properties hold:
\begin{itemize}
\item[(i)] For almost all \(s\in(0,\tau)\), the map
\(t\mapsto \Phi(s,t)\) belongs to \(L^2(0,\tau;U)\), and the process
\[
s \mapsto\int_0^\tau \Phi(s,t)\,\d W_U(t)
\]
belongs to \(L^1(0,\tau;L^2(\Omega))\).

\item[(ii)] For almost all \(t\in(0,\tau)\), the map
\(s\mapsto \Phi(s,t)\) belongs to \(L^1(0,\tau;U)\), and the function
\[
t \mapsto\int_0^\tau \Phi(s,t)\,\d s
\]
belongs to \(L^2(0,\tau;U)\).

\item[(iii)] The following identity holds in \(L^2(\Omega)\):
\[
\int_0^\tau
\left(
\int_0^\tau \Phi(s,t)\,\d W_U(t)
\right)
\d s
=
\int_0^\tau
\left(
\int_0^\tau \Phi(s,t)\,\d s
\right)
\d W_U(t).
\]
\end{itemize}
\end{lemma}
We end this section by recalling the following progressive measurability properties \cite{vanNeervenEtAl2008} of processes of the form 
$$
t \mapsto \int_0^t \Phi(t,s) \d W_U(s) 
$$
with $\Phi$ a two-parameter process with values in $\mathcal{L}(U,E)$.
\begin{proposition}\label{prop:stochastic-integral-UMD-type2}
Let $E$ be a UMD space. Assume that $\Phi: \R_+\times \R_+\times \Omega \to \mathcal{L}(U,E)$ is $U$-strongly measurable and for each $t\in \R_+$, $\Phi(t,\cdot)$ is adapted and has paths in $\gamma(L^2(\R_+,U),E)$ almost surely. Then the process $\zeta : \R_+\times \Omega \to E$, given by 
$$
\zeta(t):=\int_0^t \Phi(t,s) \d W_U(s),
$$
has a version which is adapted and strongly measurable. 
\end{proposition}
\section{Main results: Solution concepts and well-posedness}
\label{sec:solution-concepts}

In this section, we study the abstract stochastic evolution equation
\eqref{System} under Assumptions \ref{ASS1}, \ref{ASS3} and \ref{ASS4}. From now on, we assume that \(X\) is a separable UMD Banach space of type \(2\), that \(X_1\subset X\) is a closed subspace, and that \(Y\)
is a separable UMD Banach space of type \(2\). Let $(\Omega,\mathcal A,\mathbb P,\mathbb F)$ be a filtered probability space with increasing family of filtration $\mathbb F=(\mathcal F_t)_{t\geq0}$
and \(W_H\) an \(H\)-cylindrical Brownian motion adapted to \(\mathbb F\).
The coefficients \(F\) and \(G\) are defined on the phase space \(Y\):
\[
F:\mathbb R_+\times Y\to X,
\qquad
G:\mathbb R_+\times Y\to \gamma(H,X_1).
\]
The precise measurability, Lipschitz and growth assumptions on \(F\) and \(G\)
will be stated in Assumption \ref{ASS-FG} below.

As already emphasized in the introduction, the main difficulty is to give a
rigorous meaning to the stochastic convolution
\[
t\mapsto
\int_0^t S_A(t-s)G(s,u(s))\,\d W_H(s)
\]
in the integrated semigroup framework. More precisely, we need to prove that
this stochastic convolution is well defined and sufficiently regular in time so
that the derivative
\begin{equation}\label{Diff-formula}
\frac{\d}{\d t}
\int_0^t S_A(t-s)G(s,u(s))\,\d W_H(s)\qquad  \text{in} \qquad (Y,\|\cdot\|_Y)    
\end{equation}
or equivalently, the approximation formula
\begin{equation}\label{Approx-formula}
\lim_{\lambda\to+\infty}
\int_0^t
T_{A_{0Y}}(t-s)\lambda (\lambda-A)^{-1} G(s,u(s))\,\d W_H(s) \qquad \text{in} \qquad (Y,\|\cdot\|_Y)
\end{equation}
exists. The goal of this section is to introduce a notion of mild solution to
\eqref{System} based on the integrated semigroup \(S_A\), and to prove
existence and uniqueness in the space \(Y\). To this end, recall that under
Assumptions \ref{ASS1}, \ref{ASS3} and \ref{ASS4}, one has
\[
\{S_A(t)\}_{t\geq 0}\subset \mathcal L(X,Y).
\]

In order to define the stochastic convolution in the above framework, we need
an additional regularity property of the integrated semigroup on the subspace
where the stochastic coefficient takes its values. More precisely, we require
that the map \(t\mapsto S_A(t)_{\mid X_1}\), viewed as an
\(\mathcal L(X_1,Y)\)-valued function, has enough time regularity on bounded
time intervals.

\begin{assumption}\label{ASS-SA-derivative}
There exist
\[
\alpha\in\left[0,\frac12\right),
\qquad
C_\alpha\geq0,
\qquad
\nu_\alpha\in\mathbb R,
\]
and a family
\[
\{D_A(t)\}_{t>0}\subset\mathcal L(X_1,Y)
\]
such that the following properties hold.

\begin{itemize}
\item[(i)] For every \(x\in X_1\), the map
\[
t\mapsto D_A(t)x
\]
is strongly measurable on \((0,+\infty)\), and
\begin{equation}\label{eq:SA-derivative-representation}
S_A(t)x
=
\int_0^t D_A(s)x\,\d s,
\qquad t\geq0.
\end{equation}

\item[(ii)] For every \(t>0\),
\begin{equation}\label{eq:SA-prime-singular-bound}
\|D_A(t)\|_{\mathcal L(X_1,Y)}
\leq
\frac{C_\alpha e^{\nu_\alpha t}}{t^\alpha}.
\end{equation}
\end{itemize}
\end{assumption}

For notational simplicity, we write
\[
S_A'(t)x:=D_A(t)x,
\qquad t>0,\quad x\in X_1.
\]
Thus, for every \(x\in X_1\), the map
\[
t\mapsto S_A(t)x
\]
is locally absolutely continuous with values in \(Y\), and
\[
\frac{\d}{\d t}S_A(t)x=S_A'(t)x
\]
for almost every \(t>0\).
We now give the precise assumption on the nonlinear maps $F$ and $G$. 
\begin{lemma}\label{lem:SA-prime-intertwining}
Assume that Assumptions \ref{ASS1}, \ref{ASS3} and
\ref{ASS-SA-derivative} are satisfied. Then, for every \(h\geq0\),
\(x\in X_1\), and almost every \(t>0\),
\begin{equation}\label{eq:SA-prime-intertwining}
S_A'(t+h)x
=
T_{A_{0Y}}(h)S_A'(t)x.
\end{equation}
Moreover, for every \(\lambda>\omega_A\),
\(x\in X_1\), and \(t\geq0\),
\begin{equation}\label{eq:resolvent-SA}
(\lambda-A_Y)^{-1}S_A(t)x
=
\int_0^t
T_{A_{0Y}}(s)(\lambda-A)^{-1}x\,\d s,
\end{equation}
and consequently, for almost every \(t>0\),
\begin{equation}\label{eq:resolvent-SA-prime}
(\lambda-A_Y)^{-1}S_A'(t)x
=
T_{A_{0Y}}(t)(\lambda-A)^{-1}x.
\end{equation}
\end{lemma}

\begin{proof}
From \eqref{constant-var},
\[
S_A(t+h)x-S_A(h)x
=
T_{A_{0Y}}(h)S_A(t)x.
\]
Using \eqref{eq:SA-derivative-representation}, we obtain
\[
\int_0^t S_A'(s+h)x\,\d s
=
\int_0^t T_{A_{0Y}}(h)S_A'(s)x\,\d s.
\]
Hence \eqref{eq:SA-prime-intertwining} follows by uniqueness of
Bochner derivatives.

To prove \eqref{eq:resolvent-SA}, fix \(\lambda>\omega_A\). Formula
\eqref{e1}, with \(\mu=\lambda\), gives
\[
S_A(t)x
=
\lambda\int_0^t
T_{A_{0Y}}(s)(\lambda-A)^{-1}x\,\d s
+
(\lambda-A)^{-1}x
-
T_{A_{0Y}}(t)(\lambda-A)^{-1}x.
\]
On the other hand,
\[
z(t):=
\int_0^t
T_{A_{0Y}}(s)(\lambda-A)^{-1}x\,\d s
\]
belongs to \(D(A_Y)\), and
\[
(\lambda-A_Y)z(t)=S_A(t)x.
\]
This proves \eqref{eq:resolvent-SA}. Differentiating both sides yields
\eqref{eq:resolvent-SA-prime}.
\end{proof}
\begin{assumption}\label{ASS-FG}
The maps
\[
F:\mathbb R_+\times Y\times\Omega\to X,
\qquad
G:\mathbb R_+\times Y\times\Omega\to \gamma(H,X_1)
\]
satisfy the following conditions.

\begin{itemize}
\item[(i)] For every \(y\in Y\), the processes
\[
(t,\omega)\mapsto F(t,y;\omega),
\qquad
(t,\omega)\mapsto G(t,y;\omega)
\]
are progressively measurable on \([0,\tau]\times\Omega\), with values in
\(X\) and \(\gamma(H,X_1)\), respectively. Moreover, for almost every
\(\omega\in\Omega\), the map
\[
t\mapsto F(t,y;\omega)
\]
belongs to \(C([0,\tau];X)\).
\item[(iii)] There exists a constant \(L_\tau>0\) depending continuously on $\tau$ such that, for all
\(t\in[0,\tau]\), almost every \(\omega\in\Omega\), and all
\(y_1,y_2\in Y\),
\[
\|F(t,y_1;\omega)-F(t,y_2;\omega)\|_X
+
\|G(t,y_1;\omega)-G(t,y_2;\omega)\|_{\gamma(H,X_1)}
\leq
L_\tau \|y_1-y_2\|_Y .
\]
\item[(iv)] For almost every \(\omega\in\Omega\), almost every \(t\in(0,\tau)\), and
all \(y\in Y\),
\[
\|F(t,y;\omega)\|_X
+
\|G(t,y;\omega)\|_{\gamma(H,X_1)}
\leq
L_\tau(1+\|y\|_Y).
\]
\end{itemize}
\end{assumption}
Next, we prove that the stochastic convolution associated with the derivative
of the integrated semigroup is well defined.
\begin{lemma}\label{lem:stoch-conv-SA-prime}
Assume that Assumptions \ref{ASS1}, \ref{ASS3}, \ref{ASS4},
\ref{ASS-SA-derivative} and \ref{ASS-FG} are satisfied. Assume in addition that \(Y\)
is a separable UMD Banach space of type \(2\). Let \(u\) be an adapted process with
paths in \(C([0,\tau];Y)\). Then, for each \(t\in[0,\tau]\), the stochastic
integral
\[
\int_0^t S_A'(t-s)G(s,u(s))\,\d W_H(s)
\]
is well defined as a \(Y\)-valued random variable. Moreover, if \(u\in L^2(\Omega;C([0,\tau];Y))\) then
\[
s\mapsto S_A'(t-s)G(s,u(s))
\]
belongs to
\[
L^2_{\mathcal P}\big(\Omega;L^2(0,t;\gamma(H,Y))\big).
\]
\end{lemma}
\begin{proof}
Let \(t\in[0,\tau]\) be fixed. Since \(u\) is adapted with continuous
\(Y\)-valued paths, it is progressively measurable. Hence, by Assumption
\ref{ASS-FG}, the map $s\mapsto G(s,u(s))$ is progressively measurable with values in \(\gamma(H,X_1)\). For almost every \(s\in(0,t)\), the operator $S_A'(t-s):X_1\to Y$ is bounded. Moreover, Assumption \ref{ASS-SA-derivative} ensures that $S_A'(\cdot)_{\mid X_1}\in L^2(0,t;\mathcal L(X_1,Y))$. Using the ideal property of \(\gamma\)-radonifying operators, we obtain $S_A'(t-s)G(s,u(s))\in \gamma(H,Y)$ for almost every \(s\in(0,t)\), and
\[
\|S_A'(t-s)G(s,u(s))\|_{\gamma(H,Y)}
\leq
\|S_A'(t-s)\|_{\mathcal L(X_1,Y)}
\|G(s,u(s))\|_{\gamma(H,X_1)}.
\]
By the growth assumption on \(G\), we have, for almost every
\((s,\omega)\in[0,\tau]\times\Omega\),
\[
\|G(s,u(s,\omega);\omega)\|_{\gamma(H,X_1)}
\leq
L_\tau\big(1+\|u(s,\omega)\|_Y\big).
\]
It follows that, almost surely,
\[
\begin{aligned}
&\int_0^t
\|S_A'(t-s)G(s,u(s))\|_{\gamma(H,Y)}^2\,\d s  \\
&\qquad\leq
L_\tau^2
\left(1+\sup_{r\in[0,\tau]}\|u(r)\|_Y\right)^2
\int_0^t
\|S_A'(t-s)\|_{\mathcal L(X_1,Y)}^2\,\d s .
\end{aligned}
\]
The last integral is finite by Assumption \ref{ASS-SA-derivative}. Therefore $s\mapsto S_A'(t-s)G(s,u(s))$
belongs to \(L^2(0,t;\gamma(H,Y))\) almost surely and is progressively
measurable. If, in addition, \(u\in L^2(\Omega;C([0,\tau];Y))\), the previous estimate
also gives
\[
S_A'(t-\cdot)G(\cdot,u(\cdot))
\in
L^2_{\mathcal P}\big(\Omega;L^2(0,t;\gamma(H,Y))\big).
\]
Applying Proposition \ref{prop:stochastic-integral-UMD-type2-0} with \(E=Y\),
we deduce that, for each fixed \(t\in[0,\tau]\),
\[
\int_0^t S_A'(t-s)G(s,u(s))\,\d W_H(s)
\]
is well defined as a \(Y\)-valued random variable.
\end{proof}

Next, we prove the following lemma. 
\begin{lemma}\label{lem:continuity-stoch-conv-SA-prime}
Assume that Assumptions \ref{ASS1}, \ref{ASS3}, \ref{ASS4},
\ref{ASS-SA-derivative} and \ref{ASS-FG} are satisfied. Assume in addition that
\(Y\) is a separable UMD Banach space of type \(2\). Let \(p\geq 2\) be such
that $\alpha+\tfrac1p<\tfrac12,$
and let \(u\in L^p(\Omega;C([0,\tau];Y))\) be an adapted process. Then the
process
\[
t\mapsto \int_0^t S_A'(t-s)G(s,u(s))\,\d W_H(s)
\]
admits a \(Y\)-valued continuous version on \([0,\tau]\). Moreover, for every
$\beta\in\left(\tfrac1p,\tfrac12-\alpha\right),$
there exists a constant \(C_{\alpha,\beta,p}>0\), independent of \(\tau\) and
\(u\), such that
\[
\begin{aligned}
&\left(
\mathbb E\sup_{t\in[0,\tau]}
\left\|
\int_0^t S_A'(t-s)G(s,u(s))\,\d W_H(s)
\right\|_Y^p
\right)^{1/p}
\\
&\qquad\leq
C_{\alpha,\beta,p}\,
M_\tau C_\alpha e^{\nu_\alpha^+\tau}
\tau^{\frac12-\alpha}
\left(
\mathbb E
\left(1+\sup_{s\in[0,\tau]}\|u(s)\|_Y\right)^p
\right)^{1/p},
\end{aligned}
\]
where \(\nu_\alpha^+:=\max\{\nu_\alpha,0\}\), \(C_\alpha,\nu_\alpha\) are the
constants in Assumption \ref{ASS-SA-derivative}, and
\[
M_\tau:=\sup_{0\leq t\leq \tau}
\|T_{A_{0Y}}(t)\|_{\mathcal L(Y)}.
\]
\end{lemma}
\begin{proof}
Let \(p\geq 2\) be such
that $\alpha+\tfrac1p<\tfrac12$. Choose $\beta\in(\tfrac1p,\tfrac12-\alpha)$. In particular,
\(\beta>\tfrac1p\) and \(\alpha+\beta<\tfrac12\). In order to use factorization method introduced in \cite{DaPrato1988} (see also \cite{vanNeervenEtAl2008}), define for each \(t\in[0,\tau]\)
\[
\zeta_\beta(t)
:=
\int_0^t
(t-s)^{-\beta}S_A'(t-s)G(s,u(s))\,\d W_H(s).
\]
We first show that \(\zeta_\beta\in L^p(\Omega;L^p(0,\tau;Y))\).
By the stochastic integration estimate in UMD spaces of type \(2\), the ideal
property of \(\gamma\)-radonifying operators, Assumption
\ref{ASS-SA-derivative}, and the growth assumption on \(G\), we have
\[
\begin{aligned}
\mathbb E\|\zeta_\beta(t)\|_Y^p
&\leq
C_p\,
\mathbb E
\left(
\int_0^t
(t-s)^{-2\beta}
\|S_A'(t-s)G(s,u(s))\|_{\gamma(H,Y)}^2
\,\d s
\right)^{p/2}
\\
&\leq
C_p\,
\mathbb E
\left(
\int_0^t
(t-s)^{-2\beta}
\|S_A'(t-s)\|_{\mathcal L(X_1,Y)}^2
\|G(s,u(s))\|_{\gamma(H,X_1)}^2
\,\d s
\right)^{p/2}
\\
&\leq
C_{\tau,p}
\mathbb E
\left(1+\sup_{s\in[0,\tau]}\|u(s)\|_Y\right)^p
\left(
\int_0^t
(t-s)^{-2(\alpha+\beta)}
\,\d s
\right)^{p/2}.
\end{aligned}
\]
Since \(\alpha+\beta<1/2\), the last integral is finite and uniformly bounded
for \(t\in[0,\tau]\). Therefore
\[
\sup_{t\in[0,\tau]}
\mathbb E\|\zeta_\beta(t)\|_Y^p
<\infty.
\]
In particular,
\[
\mathbb E\int_0^\tau \|\zeta_\beta(t)\|_Y^p\,\d t<\infty,
\]
and hence
\[
\zeta_\beta\in L^p(\Omega;L^p(0,\tau;Y)).
\]
For \(\varphi\in L^p(0,\tau;Y)\), define
\[
(R_\beta\varphi)(t)
:=
\frac{\sin(\pi\beta)}{\pi}
\int_0^t
(t-r)^{\beta-1}
T_{A_{0Y}}(t-r)\varphi(r)\,\d r,
\qquad t\in[0,\tau].
\]
and observe that using \eqref{SA-TA} we have 
\[
(R_\beta\varphi)(t)
:=
\frac{\sin(\pi\beta)}{\pi}
\int_0^t
(t-r)^{\beta-1}T_{A_{0Y}}(t-r)\varphi(r)\,\d r.
\qquad t\in[0,\tau].
\]
Since \(\{T_{A_{0Y}}(t)\}_{t\geq 0}\) is a strongly continuous semigroup on \(Y\), it is bounded on
compact time intervals. Hence there exists \(M_\tau>0\) such that
\[
\|T_{A_{0Y}}(t)\|_{\mathcal L(Y)}\leq M_\tau,
\qquad 0\leq t\leq \tau.
\]
Therefore
\[
\|(R_\beta\varphi)(t)\|_Y
\leq
C_\beta M_\tau
\int_0^t
(t-r)^{\beta-1}\|\varphi(r)\|_Y\,\d r.
\]
Since \(\beta>1/p\), the fractional integral operator
\[
\varphi\mapsto
\left(
t\mapsto
\int_0^t (t-r)^{\beta-1}\varphi(r)\,\d r
\right)
\]
maps \(L^p(0,\tau;Y)\) continuously into \(C([0,\tau];Y)\). Thus
\[
R_\beta:L^p(0,\tau;Y)\rightarrow C([0,\tau];Y)
\]
is bounded. Since \(\zeta_\beta\in L^p(\Omega;L^p(0,\tau;Y))\), it follows that
\[
R_\beta\zeta_\beta\in L^p(\Omega;C([0,\tau];Y)).
\]
In the following, we prove that
\[
R_\beta\zeta_\beta(t)
=
\int_0^t S_A'(t-s)G(s,u(s))\,\d W_H(s),
\qquad t\in[0,\tau].
\]
To this end, let \(x^*\in Y^*\). For \(t\in[0,\tau]\), we have
\[
\begin{aligned}
\left\langle R_\beta\zeta_\beta(t),x^*\right\rangle
&=
\frac{\sin(\pi\beta)}{\pi}
\int_0^t
(t-r)^{\beta-1}
\left\langle
S_A'(t-r)\zeta_\beta(r),x^*
\right\rangle
\,\d r.
\end{aligned}
\]
To complete the proof, we use the stochastic Fubini theorem. We first show
that it is applicable. To do so, set
\[
\Psi(r,s)
:=
\mathbf 1_{\{0<s<r<t\}}
(t-r)^{\beta-1}(r-s)^{-\beta}
\Big(
T_{A_{0Y}}(t-r)
S_A'(r-s)G(s,u(s))
\Big)^*x^*.
\]
Then \(\Psi(r,s)\) is \(H\)-valued and strongly measurable. Moreover,
\[
\begin{aligned}
\|\Psi(r,s)\|_H
&\leq
\mathbf 1_{\{0<s<r<t\}}
(t-r)^{\beta-1}(r-s)^{-\beta}
\|S_A'(t-s)\|_{\mathcal L(X_1,Y)}
\|G(s,u(s))\|_{\gamma(H,X_1)}
\|x^*\|_{Y^*}.
\end{aligned}
\]
By Assumption \ref{ASS-SA-derivative} and the growth condition on \(G\), we have,
almost surely,
\[
\|\Psi(r,s)\|_H
\leq
C_\tau L_\tau
\left(1+\sup_{\sigma\in[0,\tau]}\|u(\sigma)\|_Y\right)
\|x^*\|_{Y^*}
\mathbf 1_{\{0<s<r<t\}}
(t-r)^{\beta-1}(r-s)^{-\beta}(t-s)^{-\alpha}.
\]
Therefore,
\[
\begin{aligned}
&\int_0^t
\left(
\int_0^t \|\Psi(r,s)\|_H^2\,\d s
\right)^{1/2}\d r
\\
&\leq
C_\tau L_\tau
\left(1+\sup_{\sigma\in[0,\tau]}\|u(\sigma)\|_Y\right)
\|x^*\|_{Y^*}
\int_0^t
(t-r)^{\beta-1}
\left(
\int_0^r
(r-s)^{-2\beta}(t-s)^{-2\alpha}\,\d s
\right)^{1/2}
\d r
\\
&\leq
C_\tau L_\tau
\left(1+\sup_{\sigma\in[0,\tau]}\|u(\sigma)\|_Y\right)
\|x^*\|_{Y^*}
\int_0^t
(t-r)^{\beta-1}
\left(
\int_0^r
(r-s)^{-2(\beta+\alpha)}\,\d s
\right)^{1/2}
\d r.
\end{aligned}
\]
Since \(\alpha+\beta<1/2\), it follows that
\[
\int_0^t
\left(
\int_0^t \|\Psi(r,s)\|_H^2\,\d s
\right)^{1/2}\d r
<\infty
\quad \text{almost surely}.
\]
Hence the stochastic Fubini theorem applies and we obtain
\[
\begin{aligned}
\left\langle R_\beta\zeta_\beta(t),x^*\right\rangle
&=
\int_0^t
\left[
\frac{\sin(\pi\beta)}{\pi}
\int_s^t
(t-r)^{\beta-1}(r-s)^{-\beta}\,\d r
\right]
\big(S_A'(t-s)G(s,u(s))\big)^*x^*
\,\d W_H(s).
\end{aligned}
\]
By Lemma \ref{lem:SA-prime-intertwining},
\[
T_{A_{0Y}}(t-r)S_A'(r-s)
=
S_A'(t-s)
\]
for almost every \(0<s<r<t\). Since
\[
\int_s^t
(t-r)^{\beta-1}(r-s)^{-\beta}\,\d r
=
\frac{\pi}{\sin(\pi\beta)},
\]
it follows that
\[
\left\langle R_\beta\zeta_\beta(t),x^*\right\rangle
=
\int_0^t
\big(S_A'(t-s)G(s,u(s))\big)^*x^*
\,\d W_H(s).
\]
Equivalently,
\[
\left\langle R_\beta\zeta_\beta(t),x^*\right\rangle
=
\left\langle
\int_0^t S_A'(t-s)G(s,u(s))\,\d W_H(s),
x^*
\right\rangle.
\]
Since this identity holds for every \(x^*\in Y^*\), we conclude that
\[
R_\beta\zeta_\beta(t)
=
\int_0^t S_A'(t-s)G(s,u(s))\,\d W_H(s),
\qquad t\in[0,\tau].
\]
But \(R_\beta\zeta_\beta\in L^p(\Omega;C([0,\tau];Y))\). Therefore the process
\[
t\mapsto
\int_0^t S_A'(t-s)G(s,u(s))\,\d W_H(s)
\]
admits a \(Y\)-valued continuous version on \([0,\tau]\). Moreover, using the boundedness estimate for \(R_\beta\), we obtain
\[
\begin{aligned}
&\left(
\mathbb E\sup_{t\in[0,\tau]}
\left\|
\int_0^t S_A'(t-s)G(s,u(s))\,\d W_H(s)
\right\|_Y^p
\right)^{1/p}
\\
&\qquad\leq
C_\beta M_\tau
\left\|
t\mapsto t^{\beta-1}
\right\|_{L^{p'}(0,\tau)}
\left(
\mathbb E\int_0^\tau \|\zeta_\beta(r)\|_Y^p\,\d r
\right)^{1/p}
\\
&\qquad\leq
C_{\alpha,\beta,p}\,
M_\tau\,
\tau^{\beta-\frac1p}
\left(
\mathbb E\int_0^\tau \|\zeta_\beta(r)\|_Y^p\,\d r
\right)^{1/p}.
\end{aligned}
\]
On the other hand, from the previous estimate on \(\zeta_\beta\),
\[
\left(
\mathbb E\int_0^\tau \|\zeta_\beta(r)\|_Y^p\,\d r
\right)^{1/p}
\leq
C_{\alpha,\beta,p}\,
C_\alpha e^{\nu_\alpha^+\tau}\,
\tau^{\frac1p+\frac12-\alpha-\beta}
\left(
\mathbb E
\left(1+\sup_{s\in[0,\tau]}\|u(s)\|_Y\right)^p
\right)^{1/p},
\]
where \(\nu_\alpha^+:=\max\{\nu_\alpha,0\}\). Hence
\[
\begin{aligned}
&\left(
\mathbb E\sup_{t\in[0,\tau]}
\left\|
\int_0^t S_A'(t-s)G(s,u(s))\,\d W_H(s)
\right\|_Y^p
\right)^{1/p}
\\
&\qquad\leq
C_{\alpha,\beta,p}\,
M_\tau C_\alpha e^{\nu_\alpha^+\tau}\,
\tau^{\frac12-\alpha}
\left(
\mathbb E
\left(1+\sup_{s\in[0,\tau]}\|u(s)\|_Y\right)^p
\right)^{1/p}.
\end{aligned}
\]
\end{proof}
\begin{theorem}\label{THEO-stoch-conv-G}
Assume that Assumptions \ref{ASS1}, \ref{ASS3}, \ref{ASS4},
\ref{ASS-SA-derivative} and \ref{ASS-FG} are satisfied. Assume in addition that
\(Y\) is a separable UMD Banach space of type \(2\). Let \(p\geq 2\) be such
that $\alpha+\tfrac1p<\tfrac12,$ 
and let \(u\in L^p(\Omega;C([0,\tau];Y))\) be an adapted process. Then, for each
\(t\in[0,\tau]\), the stochastic convolution
\[
\int_0^t S_A(t-s)G(s,u(s))\,\d W_H(s)
\]
is well defined and admits a \(Y\)-valued \(C^1\)-version satisfying
\begin{equation}\label{Dir-Estimate}
\frac{\d}{\d t}\int_0^t S_A(t-s)G(s,u(s))\,\d W_H(s)
=
\int_0^t S_A'(t-s)G(s,u(s))\,\d W_H(s).
\end{equation}
Furthermore, for each \(t\in[0,\tau]\), one has the following approximation
formula:
\[
\frac{\d}{\d t}\int_0^t S_A(t-s)G(s,u(s))\,\d W_H(s)
=
\lim_{\lambda\to+\infty}
\int_0^t
T_{A_{0Y}}(t-s)\lambda(\lambda-A)^{-1}G(s,u(s))\,\d W_H(s),
\]
with convergence in \((Y,\|\cdot\|_Y)\), almost surely.
\end{theorem}

\begin{proof}
Let \(u\in L^p(\Omega;C([0,\tau];Y))\) be fixed adapted process. By Assumption
\ref{ASS-FG}, the process \(s\mapsto G(s,u(s))\) is progressively measurable
with values in \(\gamma(H,X_1)\). Since \(X_1\subset X\) and
\(S_A(t)\in\mathcal L(X,Y)\), the ideal property of \(\gamma\)-radonifying
operators gives
\[
S_A(t-s)G(s,u(s))\in\gamma(H,Y),
\qquad 0\leq s\leq t.
\]
Moreover, since
\[
S_A(\cdot)_{\mid X_1}\in W^{1,q^*}((0,\tau);\mathcal L(X_1,Y)),
\qquad q^*>2,
\]
we have in particular
\[
S_A(\cdot)_{\mid X_1}\in L^2((0,\tau);\mathcal L(X_1,Y)).
\]
Using the ideal property of \(\gamma\)-radonifying operators and the growth
assumption on \(G\), we obtain
\[
\begin{aligned}
&\mathbb E\int_0^t
\|S_A(t-s)G(s,u(s))\|_{\gamma(H,Y)}^2\,\d s \\
&\qquad\leq
L_\tau^2
\mathbb E\left(1+\sup_{\sigma\in[0,\tau]}\|u(\sigma)\|_Y\right)^2
\int_0^t
\|S_A(t-s)\|_{\mathcal L(X_1,Y)}^2\,\d s.
\end{aligned}
\]
The right-hand side is finite since \(p\geq 2\),
\(u\in L^p(\Omega;C([0,\tau];Y))\), and
\(S_A(\cdot)_{\mid X_1}\in L^2((0,\tau);\mathcal L(X_1,Y))\). Therefore
\[
S_A(t-\cdot)G(\cdot,u(\cdot))
\in
L^2_{\mathcal P}(\Omega;L^2(0,t;\gamma(H,Y))),
\]
and the stochastic integral
\[
\int_0^t S_A(t-s)G(s,u(s))\,\d W_H(s)
\]
is well defined as a \(Y\)-valued random variable.

We now prove the differentiation formula. By Lemma
\ref{lem:continuity-stoch-conv-SA-prime}, the process
\[
W_G(t):=\int_0^t S_A'(t-s)G(s,u(s))\,\d W_H(s)
\]
admits a \(Y\)-valued continuous version on \([0,\tau]\). Moreover, by the
duality property of stochastic integrals, for every \(x^*\in Y^*\) and every
\(r\in[0,t]\),
\[
\langle W_G(r),x^*\rangle
=
\int_0^r
\big(S_A'(r-s)G(s,u(s))\big)^*x^*\,\d W_H(s).
\]

We first verify that the stochastic Fubini theorem can be applied. For
\(x^*\in Y^*\), set
\[
\phi(r,s):=\mathbf 1_{(0,r)}(s)
\big(S_A'(r-s)G(s,u(s))\big)^*x^*,
\qquad (r,s)\in(0,t)^2.
\]
Then \(\phi\) is strongly measurable with values in \(H\). Moreover, by the
ideal property and Assumption \ref{ASS-FG}, we have almost surely
\[
\|\phi(r,s)\|_H
\leq
\mathbf 1_{(0,r)}(s)
\|S_A'(r-s)\|_{\mathcal L(X_1,Y)}
L_\tau(1+\|u(s)\|_Y)\|x^*\|_{Y^*}.
\]
Consequently,
\[
\begin{aligned}
\int_0^t
\left(
\int_0^t \|\phi(r,s)\|_H^2\,\d s
\right)^{1/2}\d r
&\leq
L_\tau\left(1+\sup_{\sigma\in[0,\tau]}\|u(\sigma)\|_Y\right)\|x^*\|_{Y^*}
\\
&\quad \times
\int_0^t
\left(
\int_0^r \|S_A'(r-s)\|_{\mathcal L(X_1,Y)}^2\,\d s
\right)^{1/2}\d r .
\end{aligned}
\]
The last term is finite since
\(S_A'(\cdot)_{\mid X_1}\in L^2(0,t;\mathcal L(X_1,Y))\). Hence the
assumption of Lemma \ref{lem:stochastic-fubini} is satisfied. Therefore, the
stochastic Fubini theorem yields
\[
\int_0^t \langle W_G(r),x^*\rangle\,\d r
=
\int_0^t
\left(
\int_s^t
\big(S_A'(r-s)G(s,u(s))\big)^*x^*\,\d r
\right)
\d W_H(s).
\]
We now justify the passage of the duality through the deterministic integral.
Since the map
\[
r\mapsto S_A'(r-s)G(s,u(s))
\]
belongs to \(L^1(s,t;\mathcal L(H,Y))\), we have, for every \(h\in H\),
\[
\left\langle
\int_s^t S_A'(r-s)G(s,u(s))h\,\d r,\ x^*
\right\rangle
=
\int_s^t
\left\langle
S_A'(r-s)G(s,u(s))h,\ x^*
\right\rangle\,\d r.
\]
Hence
\[
\int_s^t
\big(S_A'(r-s)G(s,u(s))\big)^*x^*\,\d r
=
\left(
\int_s^t S_A'(r-s)G(s,u(s))\,\d r
\right)^*x^*
\]
in \(H\). Therefore
\[
\int_0^t \langle W_G(r),x^*\rangle\,\d r
=
\int_0^t
\left(
\int_s^t S_A'(r-s)G(s,u(s))\,\d r
\right)^*x^*
\,\d W_H(s).
\]
Since \(S_A(0)=0\), we have
\[
\int_s^t S_A'(r-s)\,\d r=S_A(t-s).
\]
It follows that
\[
\int_0^t \langle W_G(r),x^*\rangle\,\d r
=
\int_0^t
\big(S_A(t-s)G(s,u(s))\big)^*x^*\,\d W_H(s).
\]
Equivalently,
\[
\left\langle
\int_0^t W_G(r)\,\d r,x^*
\right\rangle
=
\left\langle
\int_0^t S_A(t-s)G(s,u(s))\,\d W_H(s),x^*
\right\rangle .
\]
Since this identity holds for all \(x^*\in Y^*\), we obtain
\[
\int_0^t W_G(r)\,\d r
=
\int_0^t S_A(t-s)G(s,u(s))\,\d W_H(s).
\]
Since \(W_G\) has a \(Y\)-valued continuous version, the identity
\[
\int_0^t S_A(t-s)G(s,u(s))\,\d W_H(s)=\int_0^t W_G(r)\,\d r
\]
implies that the stochastic convolution admits a \(C^1\)-version and that
\[
\frac{\d}{\d t}\int_0^t S_A(t-s)G(s,u(s))\,\d W_H(s)=W_G(t),
\]
which proves \eqref{Dir-Estimate}.

It remains to prove the approximation formula. Set
\[
W_G(t)
:=
\int_0^t
S_A'(t-s)G(s,u(s))\,\d W_H(s).
\]
By Lemma \ref{lem:SA-prime-intertwining}, for every
\(\lambda>\omega_A\),
\[
(\lambda-A_Y)^{-1}S_A'(t-s)x
=
T_{A_{0Y}}(t-s)(\lambda-A)^{-1}x,
\qquad x\in X_1,
\]
for almost every \(s\in(0,t)\).
Since \((\lambda-A_Y)^{-1}\in\mathcal L(Y)\), we may pass this
bounded operator through the stochastic integral and obtain
\[
(\lambda-A_Y)^{-1}W_G(t)
=
\int_0^t
T_{A_{0Y}}(t-s)
(\lambda-A)^{-1}G(s,u(s))
\,\d W_H(s).
\]
Multiplying by \(\lambda\), we obtain
\[
\lambda(\lambda-A_Y)^{-1}W_G(t)
=
\int_0^t
T_{A_{0Y}}(t-s)
\lambda(\lambda-A)^{-1}G(s,u(s))
\,\d W_H(s).
\]
Since \(W_G(t)\in Y\) and
\[
\lambda(\lambda-A_Y)^{-1}y\to y
\quad\text{in }Y
\]
for every \(y\in Y\), it follows that
\[
W_G(t)
=
\lim_{\lambda\to+\infty}
\int_0^t
T_{A_{0Y}}(t-s)
\lambda(\lambda-A)^{-1}G(s,u(s))
\,\d W_H(s)
\]
in \(Y\), almost surely.
\end{proof}

In order to define the notion of mild solution, it remains to show that the map
\[
t\mapsto (S_A\diamond F(\cdot,u(\cdot)))(t)
\]
is well defined and has the same path regularity and integrability properties
as \(u\).
\begin{lemma}\label{lem:deterministic-conv-F}
Assume that Assumptions \ref{ASS1}, \ref{ASS3}, \ref{ASS4} and
\ref{ASS-FG} are satisfied. Let \(p\geq 2\), and let
\(u\in L^p(\Omega;C([0,\tau];Y))\) be an adapted process. Then
\[
Z_F(t):=\big(S_A\diamond F(\cdot,u(\cdot))\big)(t),
\qquad t\in[0,\tau],
\]
is well defined. Moreover, \(Z_F\in L^p(\Omega;C([0,\tau];Y))\), and
\(Z_F\) is adapted. In particular, if \(Y\) is separable, then \(Z_F\) is
progressively measurable. Furthermore, for every \(t\in[0,\tau]\), we have almost surely 
\[
\|Z_F(t)\|_Y
\leq
\delta_Y(t)\sup_{s\in[0,t]}\|F(s,u(s))\|_X,
\]
and
\[
\left(
\mathbb E\sup_{t\in[0,\tau]}\|Z_F(t)\|_Y^p
\right)^{1/p}
\leq
C_p\,\delta_Y(\tau)L_\tau
\left(
1+
\left(
\mathbb E\sup_{t\in[0,\tau]}\|u(t)\|_Y^p
\right)^{1/p}
\right),
\]
where \(C_p>0\) depends only on \(p\).
\end{lemma}
\begin{proof}
Since \(u\in L^p(\Omega;C([0,\tau];Y))\), there exists a set
\(\Omega_0\subset\Omega\) with \(\mathbb P(\Omega_0)=1\) such that, for every
\(\omega\in\Omega_0\), \(t\mapsto u(t,\omega)\) belongs to
\(C([0,\tau];Y)\). Fix \(\omega\in\Omega_0\). By Assumption \ref{ASS-FG},
the map \(t\mapsto F(t,u(t,\omega);\omega)\) belongs to
\(C([0,\tau];X)\). Hence, by Lemma \ref{LE2.3},
\[
Z_F(t,\omega)
:=
\big(S_A\diamond F(\cdot,u(\cdot,\omega);\omega)\big)(t)
=
\frac{\d}{\d t}
\int_0^t S_A(t-s)F(s,u(s,\omega);\omega)\,\d s
\]
is well defined for every \(t\in[0,\tau]\), and
\(t\mapsto Z_F(t,\omega)\) belongs to \(C([0,\tau];Y)\). Moreover,
\[
\|Z_F(t,\omega)\|_Y
\leq
\delta_Y(t)\sup_{s\in[0,t]}
\|F(s,u(s,\omega);\omega)\|_X .
\]
Using the growth condition on \(F\), we obtain
\[
\sup_{t\in[0,\tau]}\|Z_F(t,\omega)\|_Y
\leq
\delta_Y(\tau)L_\tau
\left(1+\sup_{t\in[0,\tau]}\|u(t,\omega)\|_Y\right).
\]
We extend \(Z_F\) by zero on \(\Omega\setminus\Omega_0\). To prove
measurability and adaptedness, let \(\lambda>\omega_A\) and set
\[
Z_{F,\lambda}(t)
:=
\int_0^t
T_{A_{0Y}}(t-s)\lambda(\lambda-A)^{-1}F(s,u(s))\,\d s .
\]
Since \(u\) is adapted and \(F\) is progressively measurable, the process
\(s\mapsto F(s,u(s))\) is progressively measurable. Therefore
\(Z_{F,\lambda}(t)\) is \(\mathcal F_t\)-measurable, and hence strongly
measurable, for every \(t\in[0,\tau]\). By the deterministic approximation
formula,
\[
Z_{F,\lambda}(t)\to Z_F(t)
\quad\text{in }Y,\qquad \lambda\to+\infty .
\]
Thus \(Z_F(t)\) is \(\mathcal F_t\)-measurable for every \(t\in[0,\tau]\), and
\(Z_F\) is adapted. Since \(Z_F\) has continuous \(Y\)-valued paths, it is
strongly measurable as a \(C([0,\tau];Y)\)-valued random variable. Finally, taking the \(p\)-th power and expectation in the previous estimate
gives
\[
\mathbb E\sup_{t\in[0,\tau]}\|Z_F(t)\|_Y^p
\leq
2^{p-1}\delta_Y(\tau)^pL_\tau^p
\left(
1+
\mathbb E\sup_{t\in[0,\tau]}\|u(t)\|_Y^p
\right)
<\infty .
\]
Hence \(Z_F\in L^p(\Omega;C([0,\tau];Y))\). If \(Y\) is separable, then every
adapted process with continuous \(Y\)-valued paths is progressively measurable.
This completes the proof.
\end{proof}

\medskip
We are now in a position to introduce the solution concepts associated with
\eqref{System}. For the weak formulation, we use the adjoint graph of \(A\).
Let
\[
G(A):=\{(x,Ax):x\in D(A)\}\subset X\times X
\]
be the graph of \(A\), which is closed since \(A\) is closed. We define
\(G^*(A)\subset X^*\times X^*\) by
\[
(x^*,y^*)\in G^*(A)
\quad\Longleftrightarrow\quad
\langle Ax,x^*\rangle=\langle x,y^*\rangle,
\qquad \forall x\in D(A).
\]
By \cite[Proposition B.17]{SmithThieme2011}, \(G^*(A)\) is a closed linear
subspace of \(X^*\times X^*\), and
\[
(x,y)\in G(A)
\quad\Longleftrightarrow\quad
\langle y,x^*\rangle=\langle x,y^*\rangle,
\qquad \forall (x^*,y^*)\in G^*(A).
\]
Thus \(x\in D(A)\) and \(y=Ax\) if and only if the above identity holds for all
\((x^*,y^*)\in G^*(A)\).

When \(A\) is densely defined, \(G^*(A)\) is the graph of the usual adjoint
operator \(A^*\). A similar weak formulation was used in \cite{Filinkov2001}
for stochastic evolution equations with additive noise generated by
\(n\)-times integrated semigroups; see Definition 2 in
\cite{Filinkov2001}. Here, since \(A\) is not assumed to be densely
defined, the adjoint object may be multivalued. We therefore work with the
adjoint graph \(G^*(A)\), rather than with an adjoint operator \(A^*\).

Before stating our definition, we note that since \(X_1\subset X\) is endowed with the norm of \(X\), every \(x^*\in X^*\) defines by restriction a continuous linear functional on \(X_1\), still denoted by \(x^*\).
\begin{definition}\label{DEF-weak-sto}
Let \(u_0 : \Omega \to Y\) be given and $\mathcal{F}_0$-measurable. A \(Y\)-valued adapted process
\(u:[0,\tau]\times\Omega\to Y\) is called a weak solution to \eqref{System}
on \([0,\tau]\) if it has a strongly measurable version such that
\begin{itemize}
    \item[(i)] almost surely, the paths \(t\mapsto u(t)\) are integrable on
    \((0,\tau)\) as \(Y\)-valued functions;

    \item[(ii)] for all \(t\in[0,\tau]\) and all
    \((x^*,y^*)\in G^*(A)\), almost surely,
    \[
    \begin{aligned}
    \langle u(t),x^*\rangle
    &=
    \langle u_0,x^*\rangle
    +\int_0^t \langle u(s),y^*\rangle\,\d s
    +\int_0^t \langle F(s,u(s)),x^*\rangle\,\d s  \\
    &\quad
    +\int_0^t G(s,u(s))^*x^*\,\d W_H(s).
    \end{aligned}
    \]
\end{itemize}
\end{definition}

The above definition is the natural weak formulation of \eqref{System} in
duality with the adjoint graph of \(A\). We next introduce the corresponding
integrated formulation.

\begin{definition}\label{DEF-int-sto}
Let \(u_0 : \Omega \to Y\) be given and $\mathcal{F}_0$-measurable. A \(Y\)-valued adapted process
\(u:[0,\tau]\times\Omega\to Y\) is called an integrated solution to
\eqref{System} on \([0,\tau]\) if it has a strongly measurable version such
that
\begin{itemize}
    \item[(i)] almost surely, the paths \(t\mapsto u(t)\) are integrable on
    \((0,\tau)\) as \(Y\)-valued functions;

    \item[(ii)] for all \(t\in[0,\tau]\), almost surely,
    \[
    \int_0^t u(s)\,\d s\in D(A),
    \]
    and
    \[
    u(t)
    =
    u_0
    +
    A\int_0^t u(s)\,\d s
    +
    \int_0^t F(s,u(s))\,\d s
    +
    \int_0^t G(s,u(s))\,\d W_H(s).
    \]
\end{itemize}
\end{definition}

We finally define the mild solution. In contrast with the classical semigroup
case, the mild formulation involves the derivative of the integrated semigroup
convolution.

\begin{definition}\label{DEF-mild-sto}
Let \(u_0 : \Omega \to Y\) be given and $\mathcal{F}_0$-measurable. A \(Y\)-valued adapted process
\(u:[0,\tau]\times\Omega\to Y\) is called a mild solution to \eqref{System}
on \([0,\tau]\) if \(u\in L^2(\Omega;C([0,\tau];Y))\) and, for all
\(t\in[0,\tau]\), almost surely,
\[
u(t)
=
T_{A_{0Y}}(t)u_0
+
\big(S_A\diamond F(\cdot,u(\cdot))\big)(t)
+
\frac{\d}{\d t}
\int_0^t S_A(t-s)G(s,u(s))\,\d W_H(s).
\]
\end{definition}

The main result of this section is the following well-posedness theorem.

\begin{theorem}\label{main-result}
Assume that Assumptions \ref{ASS1}, \ref{ASS3}, \ref{ASS4},
\ref{ASS-SA-derivative} and \ref{ASS-FG} are satisfied. Assume in addition that
\(Y\) is a separable UMD Banach space of type \(2\). Let \(p\geq 2\) be such
that $\alpha+\tfrac1p<\tfrac12,$ 
and let \(u_0\in L^p(\Omega,\mathcal{F}_0;Y)\) be given. Then Problem \eqref{System} admits a unique mild solution
\[
u\in L^p(\Omega;C([0,\tau];Y)).
\]
Moreover, the following properties are equivalent:
\begin{itemize}
    \item[(i)] \(u\) is a mild solution to \eqref{System} on \([0,\tau]\) with initial condition $u_0$;
    \item[(ii)] \(u\) is an integrated solution to \eqref{System} on
    \([0,\tau]\) with initial condition $u_0$;
    \item[(iii)] \(u\) is a weak solution to \eqref{System} on \([0,\tau]\) with initial condition $u_0$.
\end{itemize}
\end{theorem}
The proof of Theorem \ref{main-result} is postponed to the next section.
\section{Proof of Theorem \ref{main-result}}\label{equivalence-SC}
We split the proof into two independent parts. We first prove the equivalence
between the three solution concepts. We then establish existence and uniqueness
of the mild solution by a fixed point argument in
\(L^p(\Omega;C([0,\tau];Y))\).

\subsection{Equivalence between the solution concepts}

We now prove the equivalence between the three notions of solutions. Let \(u_0\in L^p(\Omega,\mathcal{F}_0;Y)\) be given.  Let \(p\geq 2\) be such
that $\alpha+\tfrac1p<\tfrac12,$ 
and let
\(u\in L^p(\Omega;C([0,\tau];Y))\).

\medskip
\noindent
\textbf{Step 1: \textit{(i)} $\Rightarrow$ \textit{(ii)}.}
Assume that \(u\) is a mild solution to \eqref{System}, namely
\[
u(t)
=
T_{A_{0Y}}(t)u_0
+
\big(S_A\diamond F(\cdot,u(\cdot))\big)(t)
+
\frac{\d}{\d t}\int_0^t S_A(t-s)G(s,u(s))\,\d W_H(s).
\]
For \(\lambda>\omega_A\), set
\[
v_\lambda(t):=\lambda(\lambda-A)^{-1}u(t),
\qquad
u_{0,\lambda}:=\lambda(\lambda-A)^{-1}u_0,
\]
and
\[
F_\lambda(s,u(s)):=\lambda(\lambda-A)^{-1}F(s,u(s)),
\qquad
G_\lambda(s,u(s)):=\lambda(\lambda-A)^{-1}G(s,u(s)).
\]
Using the approximation formula for the deterministic convolution together
with Theorem \ref{THEO-stoch-conv-G}, we obtain
\[
v_\lambda(t)
=
T_{A_{0Y}}(t)u_{0,\lambda}
+
\int_0^t T_{A_{0Y}}(t-s)F_\lambda(s,u(s))\,\d s
+
\int_0^t T_{A_{0Y}}(t-s)G_\lambda(s,u(s))\,\d W_H(s).
\]
By the classical semigroup formulation, this is equivalent to
\[
v_\lambda(t)
=
u_{0,\lambda}
+
A_{0Y}\int_0^t v_\lambda(s)\,\d s
+
\int_0^t F_\lambda(s,u(s))\,\d s
+
\int_0^t G_\lambda(s,u(s))\,\d W_H(s).
\]
Rewriting this identity in terms of \(u\), we get
\[
\begin{aligned}
(\lambda-A)^{-1}
\left[
u(t)-u_0
-\int_0^t F(s,u(s))\,\d s
-\int_0^t G(s,u(s))\,\d W_H(s)
\right]
=
A_{0Y}(\lambda-A)^{-1}
\int_0^t u(s)\,\d s .
\end{aligned}
\]
Since \(\int_0^t u(s)\,\d s\in Y\), we have
\[
A_{0Y}(\lambda-A)^{-1}\int_0^t u(s)\,\d s
=
\lambda(\lambda-A)^{-1}\int_0^t u(s)\,\d s
-
\int_0^t u(s)\,\d s .
\]
It follows that
\[
\begin{aligned}
(\lambda-A)^{-1}
\left[
u(t)-u_0
-\int_0^t F(s,u(s))\,\d s
-\int_0^t G(s,u(s))\,\d W_H(s)
-\lambda\int_0^t u(s)\,\d s
\right]
=
-\int_0^t u(s)\,\d s .
\end{aligned}
\]
Therefore,
\[
\int_0^t u(s)\,\d s\in D(A),
\]
and, since \((\lambda-A)\) is bijective, we obtain
\[
u(t)
=
u_0
+
A\int_0^t u(s)\,\d s
+
\int_0^t F(s,u(s))\,\d s
+
\int_0^t G(s,u(s))\,\d W_H(s).
\]
Thus \(u\) is an integrated solution to \eqref{System}.

\medskip
\noindent
\textbf{Step 2: \textit{(ii)} $\Rightarrow$ \textit{(i)}.}
Assume conversely that \(u\) is an integrated solution to \eqref{System}, namely
\[
\int_0^t u(s)\,\d s\in D(A),
\]
and
\[
u(t)
=
u_0
+
A\int_0^t u(s)\,\d s
+
\int_0^t F(s,u(s))\,\d s
+
\int_0^t G(s,u(s))\,\d W_H(s).
\]
Multiplying this identity by \(\lambda(\lambda-A)^{-1}\), with
\(\lambda>\omega_A\), we obtain
\[
v_\lambda(t)
=
u_{0,\lambda}
+
A_{0Y}\int_0^t v_\lambda(s)\,\d s
+
\int_0^t F_\lambda(s,u(s))\,\d s
+
\int_0^t G_\lambda(s,u(s))\,\d W_H(s).
\]
Equivalently, by the classical semigroup formulation,
\[
v_\lambda(t)
=
T_{A_{0Y}}(t)u_{0,\lambda}
+
\int_0^t T_{A_{0Y}}(t-s)F_\lambda(s,u(s))\,\d s
+
\int_0^t T_{A_{0Y}}(t-s)G_\lambda(s,u(s))\,\d W_H(s).
\]
Using the deterministic approximation formula and Theorem
\ref{THEO-stoch-conv-G}, and letting \(\lambda\to+\infty\), we obtain
\[
u(t)
=
T_{A_{0Y}}(t)u_0
+
\big(S_A\diamond F(\cdot,u(\cdot))\big)(t)
+
\frac{\d}{\d t}\int_0^t S_A(t-s)G(s,u(s))\,\d W_H(s).
\]
Hence \(u\) is a mild solution to \eqref{System}.

\medskip
\noindent
\textbf{Step 3: \textit{(ii)} $\Leftrightarrow$ \textit{(iii)}.}
Let \(t\in[0,\tau]\). By definition of \(G^*(A)\), the identity
\[
\int_0^t u(s)\,\d s\in D(A),
\]
together with
\[
u(t)-u_0
-\int_0^t F(s,u(s))\,\d s
-\int_0^t G(s,u(s))\,\d W_H(s)
=
A\int_0^t u(s)\,\d s
\]
holds if and only if, for every \((x^*,y^*)\in G^*(A)\),
\[
\begin{aligned}
\left\langle
u(t)-u_0
-\int_0^t F(s,u(s))\,\d s
-\int_0^t G(s,u(s))\,\d W_H(s),
x^*
\right\rangle
=
\int_0^t \langle u(s),y^*\rangle\,\d s .
\end{aligned}
\]
Equivalently,
\[
\begin{aligned}
\langle u(t),x^*\rangle
&=
\langle u_0,x^*\rangle
+
\int_0^t \langle u(s),y^*\rangle\,\d s
+
\int_0^t \langle F(s,u(s)),x^*\rangle\,\d s  \\
&\quad
+
\int_0^t G(s,u(s))^*x^*\,\d W_H(s).
\end{aligned}
\]
This is precisely the weak formulation. Hence the integrated and weak
formulations are equivalent.

This completes the proof of the equivalence between the mild, integrated, and
weak formulations. We now turn to the existence and uniqueness of mild
solutions for the full problem \eqref{System}.
\subsection{Existence and uniqueness of the solution}
Let \(p\geq 2\) be such
that $\alpha+\tfrac1p<\tfrac12$ and set
\[
\mathcal X_\tau
:=
\left\{
u\in L^p(\Omega;C([0,\tau];Y)):
u \text{ is adapted}
\right\},
\]
endowed with the norm
\[
\|u\|_{\mathcal X_\tau}
:=
\left(
\mathbb E\sup_{t\in[0,\tau]}\|u(t)\|_Y^p
\right)^{1/p}.
\]
The space \(\mathcal X_\tau\) is a closed subspace of
\(L^p(\Omega;C([0,\tau];Y))\), and therefore is a Banach space.
Choose $\beta\in(\tfrac1p,\tfrac12-\alpha)$. Let \(u_0\in L^p(\Omega,\mathcal{F}_0;Y)\) be given and fixed. For \(u\in\mathcal X_\tau\), define
\[
(\Gamma u)(t)
:=
T_{A_{0Y}}(t)u_0
+
\big(S_A\diamond F(\cdot,u(\cdot))\big)(t)
+
\big(S_A\diamond_{W_H}G(\cdot,u(\cdot))\big)(t),
\]
where
\[
\big(S_A\diamond_{W_H}G(\cdot,u(\cdot))\big)(t)
:=
\frac{\d}{\d t}
\int_0^t S_A(t-s)G(s,u(s))\,\d W_H(s).
\]
By Lemma \ref{lem:deterministic-conv-F} and Theorem
\ref{THEO-stoch-conv-G}, the map \(\Gamma\) is well defined from
\(\mathcal X_\tau\) into itself. Let \(u,v\in\mathcal X_\tau\). For the deterministic term, using the Lipschitz
condition on \(F\) and Lemma \ref{lem:deterministic-conv-F}, we obtain
\[
\left\|
S_A\diamond\big(F(\cdot,u(\cdot))-F(\cdot,v(\cdot))\big)
\right\|_{\mathcal X_\tau}
\leq
C_p\delta_Y(\tau)L_\tau
\|u-v\|_{\mathcal X_\tau}.
\]

We now estimate the stochastic term. Set
\[
\Phi(s):=G(s,u(s))-G(s,v(s)).
\]
Then
\[
\big(S_A\diamond_{W_H}[G(\cdot,u(\cdot))-G(\cdot,v(\cdot))]\big)(t)
=
\int_0^t S_A'(t-s)\Phi(s)\,\d W_H(s).
\]
By Lemma \ref{lem:continuity-stoch-conv-SA-prime}, applied to the difference
\(G(\cdot,u(\cdot))-G(\cdot,v(\cdot))\), we have
\[
\begin{aligned}
&\left\|
S_A\diamond_{W_H}[G(\cdot,u(\cdot))-G(\cdot,v(\cdot))]
\right\|_{\mathcal X_\tau}
\\
&\qquad\leq
C_{\alpha,\beta,p}\,
M_\tau C_\alpha e^{\nu_\alpha^+\tau}
\tau^{\frac12-\alpha}
\left(
\mathbb E
\sup_{s\in[0,\tau]}
\|G(s,u(s))-G(s,v(s))\|_{\gamma(H,X_1)}^p
\right)^{1/p}.
\end{aligned}
\]
Using the Lipschitz condition on \(G\), we deduce
\[
\left\|
S_A\diamond_{W_H}[G(\cdot,u(\cdot))-G(\cdot,v(\cdot))]
\right\|_{\mathcal X_\tau}
\leq
C_{\alpha,\beta,p}\,
M_\tau C_\alpha e^{\nu_\alpha^+\tau}
L_\tau
\tau^{\frac12-\alpha}
\|u-v\|_{\mathcal X_\tau}.
\]
Consequently,
\[
\|\Gamma u-\Gamma v\|_{\mathcal X_\tau}
\leq
\widetilde{C}_p L_\tau
\left[\delta_Y(\tau)
+
M_\tau e^{\nu_\alpha^+\tau}
\tau^{\frac12-\alpha}
\right]
\|u-v\|_{\mathcal X_\tau},
\]
where \(\widetilde{C}_p\) depends only on \(\alpha,\beta\) and \(p\), and is
independent of \(u_0\). Moreover, Lemma
\ref{lem:continuity-stoch-conv-SA-prime} and Lemma
\ref{lem:deterministic-conv-F} imply that
\begin{equation}\label{Eq-final}
\|\Gamma u\|_{\mathcal X_\tau}
\leq
M_Y e^{\omega_Y^+ \tau}
\|u_0\|_{L^p(\Omega;Y)}
+
\widehat{C}_p L_\tau
\left[
\delta_Y(\tau)
+
M_\tau e^{\nu_\alpha^+\tau}
\tau^{\frac12-\alpha}
\right]
\left(1+\|u\|_{\mathcal X_\tau}\right),
\end{equation}
where \(\omega_Y^+:=\max(0,\omega_Y)\), and where
\(\widehat{C}_p\) depends only on \(\alpha,\beta\) and \(p\), but not on
\(u_0\).

Since \(\delta_Y(\tau)\to0\) as \(\tau\to0^+\) and
\(\tau^{\frac12-\alpha}\to0\) as \(\tau\to0^+\), one can choose
\(\widehat{\tau}>0\), independently of \(u_0\), such that for every
\(\tau\in(0,\widehat{\tau}]\),
\[
\max(\widetilde{C}_p,\widehat{C}_p) L_\tau
\left[
\delta_Y(\tau)
+
M_\tau e^{\nu_\alpha^+\tau}
\tau^{\frac12-\alpha}
\right]
\leq \frac12 .
\]
Hence \(\Gamma\) is a strict contraction on \(\mathcal X_\tau\), and therefore
admits a unique fixed point \(u\in\mathcal X_\tau\). This fixed point is the
unique mild solution on \([0,\tau]\). Moreover, since
\[
u=\lim_{n\to+\infty}\Gamma^n 0_{\mathcal X_\tau}
\qquad \text{in } \mathcal X_\tau,
\]
estimate \eqref{Eq-final} yields
\[
\|u\|_{\mathcal X_\tau}
\leq
M_Y e^{\omega_Y^+\tau}
\|u_0\|_{L^p(\Omega;Y)}
+
\frac12\left(1+\|u\|_{\mathcal X_\tau}\right).
\]
Thus, for every \(\tau\in(0,\widehat{\tau}]\),
\[
\|u\|_{\mathcal X_\tau}
\leq
2M_Y e^{\omega_Y^+\widehat{\tau}}
\|u_0\|_{L^p(\Omega;Y)}
+1.
\]
To obtain a solution on an arbitrary bounded interval, fix \(T>0\).
Using the Lipschitz constant \(L_T\), set
\[
M_T:=\sup_{0\leq t\leq T}
\|T_{A_{0Y}}(t)\|_{\mathcal L(Y)}.
\]
Since
\[
\delta_Y(h)\to0
\quad\text{and}\quad
h^{\frac12-\alpha}\to0
\qquad\text{as }h\to0^+,
\]
there exists \(h_T>0\) such that the fixed point map is a strict
contraction on every time interval contained in \([0,T]\) whose length
is at most \(h_T\). Starting from \(u_0\) and repeating the construction
a finite number of times, with \(u(t_k)\) as initial condition at each
step, yields a unique solution on \([0,T]\). Since \(T>0\) is arbitrary,
the solution is defined on every bounded time interval.
\section{Application}\label{sec:06}

For simplicity of presentation, we focus in this section on the following
linear version of \eqref{Pb1-intro}. The nonlinear problem
\eqref{Pb1-intro} can be treated within the same abstract framework provided
that the induced nonlinear maps \(F\) and \(G\) satisfy the Lipschitz, growth
and stochastic integrability assumptions of
Section~\ref{sec:solution-concepts}. More precisely, we consider
\begin{equation}\label{Pb1-intro-App}
\begin{cases}
(\partial_t+\partial_a-\Delta_x) v(t,a,x)
=f(t,a,x),
&t>0,\ a>0,\ x \in D,\\[0.3em]
\nabla v(t,a,x)\cdot \nu(x)=h(t,a,x) Q\dot W_H(t),
&t>0,\ a>0,\ x \in \partial D,\\[0.3em]
v(t,0,x)
=g(t,x),
&t>0,\ x\in D,\\[0.3em]
v(0,a,x)
=v_0(a,x),
&a\geq 0,\ x\in D,
\end{cases}
\end{equation}
where \(D \subset \R^n\) is a bounded domain with smooth boundary
\(\partial D\).

We fix the functional parameters once and for all. Let
\begin{equation}\label{eq:c1}
\theta\geq 2,
\qquad
2\leq \rho<\frac{2\theta}{\theta-1}.
\end{equation}
Set
\begin{equation}\label{eq:c2}
p^*:=\frac{2\theta}{1+\theta},
\qquad
\eta:=p^*.
\end{equation}
Then
\begin{equation}\label{eq:c3}
\frac{1+\rho}{2\rho}+\frac1\eta
=
1+\frac1{2\rho}+\frac1{2\theta}>1.
\end{equation}
We also fix \(\kappa>1\) such that
\begin{equation}\label{eq:c4}
1+\frac1\kappa
<
\frac{1+\rho}{2\rho}+\frac1\eta.
\end{equation}

The choice \(\theta\geq2\) and \(\rho\geq2\) is made in order to work in
UMD Banach spaces of type \(2\). Indeed, \(L^\theta(D)\) is UMD of type \(2\),
and the same property is inherited by
\[
L^\rho((0,+\infty);Z),
\]
where
\[
Z=W^{1-\frac1\theta,\theta}(\partial D)\times L^\theta(D).
\]
Hence the spaces introduced below are compatible with the stochastic
integration framework of Section~\ref{Section:Radonifying}. The upper bound
\[
\rho<\frac{2\theta}{\theta-1}
\]
ensures
\[
\frac1\rho+\frac1{p^*}>1,
\]
which is the coupling condition required in the deterministic construction of
\(A=\overline{B+C}\). Finally, the choice of \(\kappa\) in \eqref{eq:c4}
ensures that the deterministic convolution estimate in
\cite[Theorem 4.1]{Ducrot2021} applies.

We impose the following assumptions on the data.

\begin{assumption}\label{ass:data-app}
The deterministic data satisfy
\[
f\in C\big([0,+\infty);
L^\rho((0,+\infty);L^\theta(D))\big),
\]
and
\[
g\in C([0,+\infty);L^\theta(D)).
\]
Moreover,
\[
v_0\in L^\rho((0,+\infty);L^\theta(D)).
\]
\end{assumption}

\begin{assumption}\label{ass:noise-app}
Let \(H\) be a separable Hilbert space and let \(W_H\) be an
\(H\)-cylindrical Brownian motion. Assume that
\[
Q\in
\gamma\left(
H,
W^{1-\frac1\theta,\theta}(\partial D)
\right).
\]
For almost every \(a>0\) and every \(t\geq0\), assume that
\[
\xi\longmapsto h(t,a,\cdot)Q\xi
\]
belongs to
\[
\gamma\left(
H,
W^{1-\frac1\theta,\theta}(\partial D)
\right).
\]
Moreover, assume that the map
\[
t\longmapsto
\left[
a\longmapsto
\big(\xi\longmapsto h(t,a,\cdot)Q\xi\big)
\right]
\]
is strongly measurable from \([0,+\infty)\) into
\[
L^\rho\left(
(0,+\infty);
\gamma\left(
H,W^{1-\frac1\theta,\theta}(\partial D)
\right)
\right),
\]
and that, for every \(\tau>0\),
\[
\sup_{t\in[0,\tau]}
\left(
\int_0^\infty
\left\|
\xi\mapsto h(t,a,\cdot)Q\xi
\right\|_{
\gamma\left(
H,W^{1-\frac1\theta,\theta}(\partial D)
\right)
}^{\rho}
\,\d a
\right)^{1/\rho}
<\infty.
\]
\end{assumption}

We now reformulate \eqref{Pb1-intro-App} as an abstract Cauchy problem,
following the deterministic construction in \cite{Ducrot2021}. Consider
\[
Z:=W^{1-\frac{1}{\theta},\theta}(\partial D)\times L^\theta(D).
\]
Let \(K:D(K)\subset Z\to Z\) be defined by
\begin{equation}
K
\begin{pmatrix}
0\\
\psi
\end{pmatrix}
=
\begin{pmatrix}
-\nabla\psi\cdot\nu\\
\Delta_x\psi
\end{pmatrix},
\qquad
D(K):=\{0\}\times W^{2,\theta}(D).
\end{equation}
Denote by
\[
K_0:D(K_0)\subset\overline{D(K)}
\longrightarrow\overline{D(K)}
\]
the part of \(K\) in \(\overline{D(K)}\), namely
\begin{equation}
K_0
\begin{pmatrix}
0\\
\psi
\end{pmatrix}
=
\begin{pmatrix}
0\\
\Delta_x\psi
\end{pmatrix},
\end{equation}
with
\[
D(K_0)
=
\{0\}\times
\left\{
\psi\in W^{2,\theta}(D):
\nabla\psi\cdot\nu=0
\text{ on }\partial D
\right\}.
\]
It is well known that \(K_0\) is sectorial
\cite{Henry1981,Yagi2009} and generates a strongly continuous analytic
semigroup \(\{T_{K_0}(t)\}_{t\geq0}\) on
\[
Z_0:=\overline{D(K)}
=
\{0\}\times L^\theta(D).
\]
Moreover, \(K\) is \(\frac1{p^*}\)-almost sectorial
\cite{DucrotEtAl2010,Ducrot2021}. In particular, \(K\) generates an analytic
semigroup
\[
\{T_K(t)\}_{t>0}\subset\mathcal L(Z,Z_0)
\]
satisfying, for every
\[
\alpha>1-\frac1{p^*}
=
\frac{\theta-1}{2\theta},
\]
the estimate
\begin{equation}\label{est-TK}
\|T_K(t)\|_{\mathcal L(Z,Z_0)}
\leq
\frac{M_K e^{\nu_Kt}}{t^\alpha},
\qquad t>0,
\end{equation}
for suitable constants
\[
M_K=M_K(\alpha)\geq1,
\qquad
\nu_K=\nu_K(\alpha)\in\R.
\]

Next, let
\begin{equation}
X:=Z_0\times L^\rho((0,+\infty),Z).
\end{equation}
Define \(B:D(B)\subset X\to X\) by
\begin{equation}
B
\begin{pmatrix}
z\\
\varphi
\end{pmatrix}
=
\begin{pmatrix}
K_0z\\
a\mapsto K\varphi(a,\cdot)
\end{pmatrix},
\qquad
D(B)
=
D(K_0)\times L^\rho((0,+\infty),D(K)).
\end{equation}
We also define \(C:D(C)\subset X\to X\) by
\begin{equation}
C
\begin{pmatrix}
0\\
\varphi
\end{pmatrix}
=
\begin{pmatrix}
-\varphi(0)\\
a\mapsto-\partial_a\varphi(a,\cdot)
\end{pmatrix},
\end{equation}
with
\[
D(C)
=
\{0_{Z_0}\}\times
\left\{
\varphi\in W^{1,\rho}((0,+\infty),Z):
\varphi(0)\in Z_0
\right\}.
\]
Consequently,
\[
B+C:D(B)\cap D(C)\longrightarrow X
\]
is given by
\[
(B+C)
\begin{pmatrix}
0\\
\varphi
\end{pmatrix}
=
\begin{pmatrix}
-\varphi(0)\\
a\mapsto
-\partial_a\varphi(a,\cdot)+K\varphi(a,\cdot)
\end{pmatrix}.
\]

We use the following consequence of
\cite[Theorem 4.1]{Ducrot2021}.

\begin{proposition}\label{prop:DMT-app}
The operator \(B+C\) is closable and its closure
\[
A:=\overline{B+C}:D(A)\subset X\to X
\]
satisfies:
\begin{itemize}
\item[\rm (i)]
\[
D(B)\cap D(C)\subset D(A),
\qquad
\overline{D(A)}
=
\overline{D(B)\cap D(C)};
\]

\item[\rm (ii)]
\(A\) satisfies Assumption~\ref{ASS1};

\item[\rm (iii)]
for every
\[
\varphi\in
L^\kappa_{\rm loc}([0,+\infty);X),
\]
the map
\[
t\mapsto(S_A*\varphi)(t)
\]
belongs to
\[
C^1([0,+\infty);\overline{D(A)}),
\]
and
\[
\|(S_A\diamond\varphi)(t)\|
\leq
M_A
\left(
\int_0^t
e^{\kappa\omega_A(t-s)}
\|\varphi(s)\|^\kappa\,\d s
\right)^{1/\kappa},
\qquad t\geq0.
\]
\end{itemize}
\end{proposition}

Let
\[
Y:=\overline{D(A)}.
\]
We first identify this space more explicitly. Since every element of
\(D(B)\cap D(C)\) has zero first component and its second component takes
values in
\[
D(K)\subset Z_0,
\]
we have
\[
\overline{D(B)\cap D(C)}
\subset
\{0_{Z_0}\}\times
L^\rho((0,+\infty),Z_0).
\]
Conversely, \(D(K_0)\) is dense in \(Z_0\), and functions with compact support
in \((0,+\infty)\) and values in \(D(K_0)\) are dense in
\(L^\rho((0,+\infty),Z_0)\) and belong to the closure of
\(D(B)\cap D(C)\). Hence
\begin{equation}\label{eq:Y-app}
Y
=
\{0_{Z_0}\}\times
L^\rho((0,+\infty),Z_0).
\end{equation}

In particular, \(Y=X_0=\overline{D(A)}\), endowed with the norm induced by
\(X\). Therefore Assumption~\ref{ASS3} is satisfied.

Moreover, Proposition~\ref{prop:DMT-app}(iii) implies
Assumption~\ref{ASS4}. Indeed, if
\(\varphi\in C([0,\tau];X)\), then
\[
\begin{aligned}
\|(S_A\diamond\varphi)(t)\|_Y
&\leq
M_A
\left(
\int_0^t
e^{\kappa\omega_A(t-s)}
\|\varphi(s)\|_X^\kappa\,\d s
\right)^{1/\kappa}
\\
&\leq
\delta_Y(t)
\sup_{s\in[0,t]}\|\varphi(s)\|_X,
\end{aligned}
\]
where
\begin{equation}\label{eq:deltaY-app}
\delta_Y(t)
:=
M_A
\left(
\int_0^t
e^{\kappa\omega_A r}\,\d r
\right)^{1/\kappa}.
\end{equation}
Clearly,
\[
\delta_Y(t)\longrightarrow0
\qquad\text{as }t\to0^+.
\]

For each \(t\geq0\), define
\[
F(t):=
\begin{pmatrix}
\begin{pmatrix}
0\\
g(t,\cdot)
\end{pmatrix}
\\[0.5em]
a\mapsto
\begin{pmatrix}
0\\
f(t,a,\cdot)
\end{pmatrix}
\end{pmatrix}.
\]
By Assumption~\ref{ass:data-app},
\begin{equation}\label{eq:F-continuous-app}
F\in C([0,+\infty);X).
\end{equation}

We now introduce the space in which the stochastic forcing takes its values.
Set
\[
Z_1
:=
W^{1-\frac1\theta,\theta}(\partial D)\times\{0\}
\subset Z
\]
and
\[
X_1
:=
\{0_{Z_0}\}\times
L^\rho((0,+\infty),Z_1).
\]
The space \(X_1\) is a closed subspace of \(X\).

For \(t\geq0\), define
\[
G(t):H\longrightarrow X_1
\]
by
\[
G(t)\xi
:=
\begin{pmatrix}
0_{Z_0}\\[0.5em]
a\mapsto
\begin{pmatrix}
h(t,a,\cdot)Q\xi\\
0
\end{pmatrix}
\end{pmatrix},
\qquad \xi\in H.
\]
By Assumption~\ref{ass:noise-app} and the standard
\(\gamma\)-Fubini isomorphism,
\begin{equation}\label{eq:G-gamma-app}
G(t)\in\gamma(H,X_1),
\qquad t\geq0,
\end{equation}
and the map
\[
t\mapsto G(t)
\]
is strongly measurable from \([0,+\infty)\) into \(\gamma(H,X_1)\).
Moreover, for every \(\tau>0\),
\begin{equation}\label{eq:G-bound-app}
\sup_{t\in[0,\tau]}
\|G(t)\|_{\gamma(H,X_1)}
<\infty.
\end{equation}

Since \(F\) and \(G\) do not depend on the state variable, the Lipschitz
conditions in Assumption~\ref{ASS-FG} are immediate. The continuity of \(F\),
together with the strong measurability and local boundedness of \(G\), also
gives the required measurability and growth conditions. Hence
Assumption~\ref{ASS-FG} is satisfied.

The initial datum \(v_0\) is identified with
\[
u_0
:=
\begin{pmatrix}
0_{Z_0}\\[0.4em]
a\mapsto
\begin{pmatrix}
0\\
v_0(a,\cdot)
\end{pmatrix}
\end{pmatrix}.
\]
By Assumption~\ref{ass:data-app} and \eqref{eq:Y-app},
\[
u_0\in Y.
\]

The stochastic transport--diffusion equation
\eqref{Pb1-intro-App} can therefore be formally written as
\begin{equation}\label{ACP-App}
\left\{
\begin{aligned}
\d u(t)
&=
[Au(t)+F(t)]\,\d t
+
G(t)\,\d W_H(t),
\qquad t>0,
\\
u(0)&=u_0\in Y.
\end{aligned}
\right.
\end{equation}
The unknown \(u(t)\) is related to \(v\) by
\[
u(t)
=
\begin{pmatrix}
0_{Z_0}\\[0.4em]
a\mapsto
\begin{pmatrix}
0\\
v(t,a,\cdot)
\end{pmatrix}
\end{pmatrix}.
\]

We now recall the representation of the integrated semigroup generated by
\(A\). Let \(\{S_C(t)\}_{t\geq0}\) denote the integrated semigroup generated
by \(C\), and let
\[
T_B(t):=\frac{\d}{\d t}S_B(t),
\qquad t>0,
\]
be the derivative semigroup associated with the integrated semigroup generated
by \(B\). According to \cite[Theorem 2.12]{Ducrot2021},
\[
S_A(t)x
=
\big(S_C\diamond T_B(t-\cdot)x\big)(t),
\qquad
t\geq0,\quad x\in X.
\]
Equivalently,
\[
S_A(t)
=
\big(S_C\diamond T_B(t-\cdot)\big)(t),
\qquad t\geq0.
\]
Moreover, the semigroup generated by the part \(A_0\) of \(A\) in \(Y\) is
given by
\[
T_{A_0}(t)
=
T_{C_0}(t)_{\mid D(B)\cap D(C)}
\circ
T_{B_0}(t)_{\mid D(B)\cap D(C)},
\qquad t\geq0.
\]

We next describe the restriction of the integrated semigroup to the noise
space \(X_1\). Let
\[
x\in X_1,
\qquad
x=
\begin{pmatrix}
0_{Z_0}\\[0.4em]
a\mapsto
\begin{pmatrix}
\phi(a,\cdot)\\
0
\end{pmatrix}
\end{pmatrix},
\]
with
\[
\phi\in
L^\rho\left(
(0,+\infty);
W^{1-\frac1\theta,\theta}(\partial D)
\right).
\]
Then \(S_A(t)x\) is obtained from the homogeneous transport--diffusion problem
with zero initial condition and zero condition at \(a=0\). More precisely, if
\[
S_A(t)x
=
\begin{pmatrix}
0_{Z_0}\\[0.4em]
a\mapsto
\begin{pmatrix}
0\\
w(t,a,\cdot)
\end{pmatrix}
\end{pmatrix},
\]
then
\[
\begin{cases}
(\partial_t+\partial_a-\Delta_x)w(t,a,x)=0,
& t>0,\ a>0,\ x\in D,\\[0.3em]
\nabla w(t,a,x)\cdot\nu(x)=\phi(a,x),
& t>0,\ a>0,\ x\in\partial D,\\[0.3em]
w(t,0,x)=0,
& t>0,\ x\in D,\\[0.3em]
w(0,a,x)=0,
& a>0,\ x\in D.
\end{cases}
\]
Integrating along the characteristics gives
\[
w(t,a,\cdot)
=
\int_0^{t\wedge a}
\left[
T_K(r)
\begin{pmatrix}
\phi(a-r,\cdot)\\
0
\end{pmatrix}
\right]_2
\,\d r,
\]
where \([\,\cdot\,]_2\) denotes the second component in
\[
Z
=
W^{1-\frac1\theta,\theta}(\partial D)
\times L^\theta(D).
\]
Thus
\begin{equation}\label{SA-t}
S_A(t)x
=
\begin{pmatrix}
0_{Z_0}\\[0.4em]
a\mapsto
\begin{pmatrix}
0\\[0.3em]
\displaystyle
\int_0^{t\wedge a}
\left[
T_K(r)
\begin{pmatrix}
\phi(a-r,\cdot)\\
0
\end{pmatrix}
\right]_2
\,\d r
\end{pmatrix}
\end{pmatrix}.
\end{equation}

\begin{lemma}\label{lem:SA-X1-derivative}
Assumption~\ref{ASS-SA-derivative} is satisfied. More precisely, for every
\[
\alpha\in
\left(
\frac{\theta-1}{2\theta},
\frac12
\right),
\]
there exist constants \(C_\alpha\geq0\) and
\(\nu_\alpha\in\R\) such that, for every \(x\in X_1\), the map
\[
t\mapsto S_A(t)x
\]
is locally absolutely continuous from \([0,+\infty)\) into \(Y\), and
\[
\|S_A'(t)x\|_Y
\leq
\frac{C_\alpha e^{\nu_\alpha t}}{t^\alpha}
\|x\|_{X_1},
\qquad t>0.
\]
\end{lemma}
\begin{proof}
Let
\[
x=
\begin{pmatrix}
0_{Z_0}\\[0.4em]
a\mapsto
\begin{pmatrix}
\phi(a,\cdot)\\
0
\end{pmatrix}
\end{pmatrix}
\in X_1,
\]
where
\[
\phi\in
L^\rho\left(
(0,+\infty);
W^{1-\frac1\theta,\theta}(\partial D)
\right).
\]
For \(t>0\), define
\[
R(t):
W^{1-\frac1\theta,\theta}(\partial D)
\longrightarrow
L^\theta(D)
\]
by
\[
R(t)\psi
:=
\left[
T_K(t)
\begin{pmatrix}
\psi\\
0
\end{pmatrix}
\right]_2.
\]
Then
\[
R(t)\in
\mathcal L\left(
W^{1-\frac1\theta,\theta}(\partial D),
L^\theta(D)
\right).
\]
By \eqref{est-TK}, for every
\[
\alpha>\frac{\theta-1}{2\theta},
\]
there exist \(C_\alpha\geq0\) and \(\nu_\alpha\in\R\) such that
\begin{equation}\label{eq:R-est}
\|R(t)\|_{
\mathcal L(
W^{1-\frac1\theta,\theta}(\partial D),
L^\theta(D))
}
\leq
\frac{C_\alpha e^{\nu_\alpha t}}{t^\alpha},
\qquad t>0.
\end{equation}

Using \eqref{SA-t}, the second component of \(S_A(t)x\) is
\[
w(t,a)
=
\int_0^{t\wedge a}
R(r)\phi(a-r)\,\d r.
\]
Fix \(t>0\) and let \(h>0\). For almost every \(a>0\),
\[
\frac{w(t+h,a)-w(t,a)}{h}
=
\frac1h
\int_{t\wedge a}^{(t+h)\wedge a}
R(r)\phi(a-r)\,\d r.
\]
If \(a\leq t\), this quantity vanishes. If \(a>t\), set
\[
b:=a-t.
\]
Then
\[
\frac{w(t+h,t+b)-w(t,t+b)}{h}
=
\frac1h
\int_0^{h\wedge b}
R(t+s)\phi(b-s)\,\d s.
\]
The candidate derivative is therefore
\[
R(t)\phi(b),
\]
or equivalently
\[
\partial_t w(t,a)
=
\mathbf 1_{\{a>t\}}
R(t)\phi(a-t).
\]

We prove the convergence in
\[
L^\rho((0,+\infty);L^\theta(D)).
\]
Extend \(\phi\) by zero to \((-\infty,0)\). We write
\[
\begin{aligned}
&
\frac{w(t+h,t+b)-w(t,t+b)}{h}
-
R(t)\phi(b)
\\
&=
\mathbf 1_{\{b>h\}}
\frac1h
\int_0^h
\Big(
R(t+s)\phi(b-s)-R(t)\phi(b)
\Big)\,\d s
\\
&\quad+
\mathbf 1_{\{0<b\leq h\}}
\left[
\frac1h
\int_0^b
R(t+s)\phi(b-s)\,\d s
-
R(t)\phi(b)
\right].
\end{aligned}
\]
Denote these terms by \(I_h(b)\) and \(J_h(b)\), respectively. Decompose
\[
I_h=I_{h,1}+I_{h,2},
\]
where
\[
I_{h,1}(b)
=
\mathbf 1_{\{b>h\}}
\frac1h
\int_0^h
R(t+s)\big[\phi(b-s)-\phi(b)\big]
\,\d s
\]
and
\[
I_{h,2}(b)
=
\mathbf 1_{\{b>h\}}
\frac1h
\int_0^h
\big[R(t+s)-R(t)\big]\phi(b)
\,\d s.
\]
Since \(t>0\), \(\{R(t+s):0\leq s\leq1\}\) is uniformly bounded in
\[
\mathcal L\left(
W^{1-\frac1\theta,\theta}(\partial D),
L^\theta(D)
\right).
\]
Consequently,
\[
\begin{aligned}
\|I_{h,1}\|_{L^\rho(0,+\infty;L^\theta(D))}
&\leq
C_t\frac1h
\int_0^h
\|\phi(\cdot-s)-\phi(\cdot)\|_{
L^\rho(
0,+\infty;
W^{1-\frac1\theta,\theta}(\partial D))
}
\,\d s.
\end{aligned}
\]
The strong continuity of translations in
\[
L^\rho\left(
0,+\infty;
W^{1-\frac1\theta,\theta}(\partial D)
\right)
\]
implies
\[
\|I_{h,1}\|_{L^\rho(0,+\infty;L^\theta(D))}
\longrightarrow0
\qquad\text{as }h\to0^+.
\]
Since \(T_K\) is analytic, \(R(\cdot)\) is continuous in operator norm on
\((0,+\infty)\). Hence
\[
\begin{aligned}
\|I_{h,2}\|_{L^\rho(0,+\infty;L^\theta(D))}
&\leq
\sup_{0\leq s\leq h}
\|R(t+s)-R(t)\|_{
\mathcal L(
W^{1-\frac1\theta,\theta}(\partial D),
L^\theta(D))}
\\
&\qquad\times
\|\phi\|_{
L^\rho(
0,+\infty;
W^{1-\frac1\theta,\theta}(\partial D))
},
\end{aligned}
\]
and therefore
\[
\|I_{h,2}\|_{L^\rho(0,+\infty;L^\theta(D))}
\longrightarrow0
\qquad\text{as }h\to0^+.
\]
It remains to estimate \(J_h\). For \(0<b\leq h\),
\[
\begin{aligned}
\|J_h(b)\|_{L^\theta(D)}
&\leq
C_t
\left[
\frac1h
\int_0^b
\|\phi(b-s)\|_{W^{1-\frac1\theta,\theta}(\partial D)}
\,\d s
+
\|\phi(b)\|_{W^{1-\frac1\theta,\theta}(\partial D)}
\right].
\end{aligned}
\]
By Jensen's inequality,
\[
\left(
\frac1h
\int_0^b
\|\phi(b-s)\|_{W^{1-\frac1\theta,\theta}(\partial D)}
\,\d s
\right)^\rho
\leq
\frac1h
\int_0^b
\|\phi(b-s)\|_{W^{1-\frac1\theta,\theta}(\partial D)}^\rho
\,\d s.
\]
It follows that
\[
\begin{aligned}
\|J_h\|_{L^\rho(0,+\infty;L^\theta(D))}^\rho
&\leq
C_t
\int_0^h
\|\phi(r)\|_{W^{1-\frac1\theta,\theta}(\partial D)}^\rho
\,\d r.
\end{aligned}
\]
Hence
\[
\|J_h\|_{L^\rho(0,+\infty;L^\theta(D))}
\longrightarrow0
\qquad\text{as }h\to0^+.
\]
Combining the previous estimates gives
\[
\frac{w(t+h,\cdot)-w(t,\cdot)}{h}
\longrightarrow
\mathbf 1_{\{\cdot>t\}}
R(t)\phi(\cdot-t)
\]
in \(L^\rho((0,+\infty);L^\theta(D))\). The analogous argument for
\(h<0\) gives the left derivative. Thus, for every \(t>0\),
\[
S_A'(t)x
=
\begin{pmatrix}
0_{Z_0}\\[0.4em]
a\mapsto
\begin{pmatrix}
0\\[0.3em]
\mathbf 1_{\{a>t\}}
R(t)\phi(a-t)
\end{pmatrix}
\end{pmatrix}.
\]
Using \eqref{eq:R-est} and the change of variable \(b=a-t\), we obtain
\[
\begin{aligned}
\|S_A'(t)x\|_Y^\rho
&=
\int_0^\infty
\|R(t)\phi(b)\|_{L^\theta(D)}^\rho\,\d b
\\
&\leq
\left(
\frac{C_\alpha e^{\nu_\alpha t}}{t^\alpha}
\right)^\rho
\int_0^\infty
\|\phi(b)\|_{W^{1-\frac1\theta,\theta}(\partial D)}^\rho
\,\d b.
\end{aligned}
\]
Therefore
\begin{equation}\label{eq:SA-prime-app}
\|S_A'(t)x\|_Y
\leq
\frac{C_\alpha e^{\nu_\alpha t}}{t^\alpha}
\|x\|_{X_1},
\qquad t>0.
\end{equation}
We now choose
\[
\alpha\in
\left(
\frac{\theta-1}{2\theta},
\frac12
\right).
\]
In particular, \(\alpha<1\), and hence
\[
S_A'(\cdot)x\in L^1(0,\tau;Y)
\]
for every \(\tau>0\). The explicit expression above also shows that
\[
t\mapsto S_A'(t)x
\]
is strongly measurable. Since \(S_A(0)x=0\), integrating the derivative on
\((\varepsilon,t)\) and then letting \(\varepsilon\to0^+\) gives
\[
S_A(t)x
=
\int_0^t S_A'(s)x\,\d s,
\qquad t\geq0.
\]
Thus \(t\mapsto S_A(t)x\) is locally absolutely continuous from
\([0,+\infty)\) into \(Y\), and \eqref{eq:SA-prime-app} proves that
Assumption~\ref{ASS-SA-derivative} is satisfied.
\end{proof}

We can now apply the abstract well-posedness result.

\begin{theorem}\label{thm:application-transport-diffusion}
Assume that \eqref{eq:c1}--\eqref{eq:c4} hold and that
Assumptions~\ref{ass:data-app} and \ref{ass:noise-app} are satisfied.
Fix
\[
\alpha\in
\left(
\frac{\theta-1}{2\theta},
\frac12
\right).
\]
Then, for every \(p\geq2\) such that
\[
\alpha+\frac1p<\frac12,
\]
every \(\tau>0\), and the initial condition \(u_0\) associated with \(v_0\)
above, problem \eqref{ACP-App} admits a unique mild solution
\[
u\in L^p(\Omega;C([0,\tau];Y)).
\]
Moreover,
\[
u(t)
=
T_{A_0}(t)u_0
+
(S_A\diamond F)(t)
+
\frac{\d}{\d t}
\int_0^t
S_A(t-s)G(s)\,\d W_H(s),
\qquad t\in[0,\tau].
\]
Consequently, this mild solution provides the integrated semigroup solution of
the stochastic transport--diffusion problem \eqref{Pb1-intro-App}.
\end{theorem}
\typeout{}
\nocite{*}
\bibliographystyle{abbrv}
\bibliography{Paper_Stochastic_2024}

%\Addresses

\end{document}